\documentclass[11pt]{article}
\usepackage{booktabs}
\usepackage{latexsym}
\usepackage{amssymb}
\usepackage{graphicx}
\usepackage{graphicx,epstopdf}
\usepackage{amsmath}
\usepackage{epsfig}
\usepackage{multicol}
\usepackage{dsfont}
\usepackage{mathrsfs}
\usepackage{xcolor}
\usepackage[skip=2pt]{caption}

\newtheorem{theorem}{Theorem}[section]
\newtheorem{lemma}[theorem]{\bf{Lemma}}
\newtheorem{prop}[theorem]{\bf{Proposition}}
\newtheorem{coro}[theorem]{\bf{Corollary}}

\newtheorem{remark}[theorem]{\bf{Remark}}

\newenvironment{pf}{{\noindent \bf Proof.\/}}{\hfill$\Box$}

\begin{document}

\title{
 The Hausdorff Dimension of Self-Affine Sets through Parallelotopes
 }

\author{Ibrahim Kirat \\
\\
\footnotesize{\emph{Department of Mathematics, Istanbul Technical University, 34469 Maslak, Istanbul, Turkey}} \\
\emph{\footnotesize{E-mail: kirat@itu.edu.tr
}} }

\date { }
\maketitle


\begin{abstract}
Let
$F\subset \mathbb{R}^n$ be a  self-affine  set  that is generated by a set ${\mathcal{T}}=\{T_1,... , T_q \} $ of real matrices
with $||\mathcal{T}||=\max ||T_j||<1$ and a set $ A= \{a_1, \cdots, a_q\}\subset \mathbb{R}^n$ so that
$F =F(\mathcal{T},A) = \bigcup _{j =1}^q T_j(F + a_j)$.
The study of the Hausdorff dimension of $F$ and related topics has been of considerable interest in recent decades.
 Most of the studies in the literature have
certain limitations. More specifically, 
either an almost-sure formula for the dimension is given or an exact formula is given in special cases. Special cases usually include self-affine sets with a separation condition or special
matrix sets ${\mathcal{T}}$ even if $n$ is fixed.

There is no single approach to the dimension problem. In this paper, our aim is to give another
approach to the dimension problem. 
For that, we  use  covers of $F$ by certain 
solid regions (actually $n$-polytopes) obtained 
from $n$-parallelepipeds. In this way, besides the formulas in the literature, 
an asymptotic formula is proposed for the dimension. 
Then, 
the Hausdorff dimension of $F$ is expressed as  the limit of a sequence of numbers obtained from  such covers. 
The advantage of this approach is that it works 
for all self-affine sets 
and does not lead to complicated theories. No separation condition is assumed in the arguments, nor do we study the overlaps of the pieces of $F$ or the topology of it. 
\end{abstract}



%
%


\section{Introduction}\label{INTRO}

\ \ \ \ \ Let $M_n({\Bbb R})$ denote the set of $n\times n$ matrices
with real entries and $M_n({\Bbb Z})$ the set of $n\times n$ integer matrices.
For a set 
${\mathcal{T}}=\{T_1,... , T_q \}\subset  M_n({\Bbb R})$ of
matrices  with joint spectral radius (denoted by $\lambda(\mathcal{T})$,  see \cite{KK1})  less than
$1$ and any set $ A= \{a_1, \cdots, a_q\}
\subset {\Bbb R}^n$, called a \emph{digit set}, there
exists a unique nonempty compact set $F=F({\mathcal{T}},A)$
satisfying
\begin{equation}\label{eqn1}
F = \bigcup _{j =1}^q T_j(F + a_j).
\end{equation}
Clearly, a sufficient condition for $\lambda(\mathcal{T})<1$ is  $||\mathcal{T}||:=\max ||T_j||<1$ (or more generally $||\mathcal{T}^k||<1$ for some integer $k\geq 1$) \cite[pp. 486-487]{KK1}, where $||\cdot||$ is a matrix norm  on $M_n({\Bbb R})$. We will assume that $q>1$ since $F$ is a singleton when $q=1$. Also, we assume that $T_j$'s are non-singular.
%
In this generality,
$F$ is called a {\it self-affine set (fractal) or a self-affine attractor}, and
can be viewed as the \emph{invariant set} or the attractor of the (affine)
{\it iterated function system} (IFS) 

\begin{equation}\label{IFS}
 \{ \ S_j(x)={T_j}(x+a_j) \ \}_{j=1}^q.
\end{equation}

There are so many papers on self-affine sets that we cannot list all of them here. That is why, we will only  mention relevant papers. We shall
study the Hausdorff dimension of such sets in this paper (see \cite[p.21]{F1}
for a discussion of the Hausdorff dimension).
We call $F$ an \emph{integral self-affine set} when $A\subset {\Bbb{Z}^n}$ and $T_1^{-1}=...=T_q^{-1}=T^{-1}\in M_n({\Bbb{Z}})$.
We sometimes write $F(T, A)$ for such $F$ to stress the dependence on $T$ and $A$.
 If, additionally,
$|\det( T^{-1} )|=q$
and the integral self-affine set $F$ has positive Lebesgue measure, then $F$
is called an \emph{integral self-affine tile}, see \cite{LW2}.
Tiles are used to cover $F$ or to deal with
the overlapping pieces of $F$ \cite{HLR}, \cite{K1}.

Let $\mathrm{dim}_H F$ denote the Hausdorff dimension of $F$. As far as we know, the great majority of the studies of ${\textrm{dim}}_H F$  have certain restrictions.
Concerning ${\textrm{dim}}_H F$, Falconer proved an almost-sure result for general
self-affine sets \cite{F2}. However, his formula does not cover a large class of self-affine sets including the Sierpi${\rm \acute{n}}$ski carpets \cite{M} or sponges \cite{KP2} (see also \cite{KK2} for another class). On the other hand, more exact results were given only in special cases. The IFS \ $\{S_j\}_{j=1}^q$ is said to satisfy
the \emph{open set condition} (OSC) if there exists a bounded nonempty
open set $U$ such that $\bigcup_{j=1}^q S_j (U)\subset U$ with the union
disjoint \cite{Mo}. The $S_j$ are called \emph{similarity transformations} if
$$|S_j(x)-S_j(y)| = c_j|x-y| \ \ \ (1\leq j\leq q),$$ where $0<c_j<1$ and $|\cdot |$ stands for the Euclidean norm.
When the $S_j$ are similarity transformations, $F$ is called a \textit{self-similar set}.
The dimension theory for self-similar sets is relatively better understood. If $F$ is  a self-similar set
 and $\{S_j\}_{j=1}^q$  satisfies the OSC, we have  ${\mathrm{dim}}_H F=s$,
 where  $s$ is the unique number satisfying
\begin{equation}\label{dim_self_similar}
\sum_1^q c_j^s=1
\end{equation}
see \cite[Theorem 2.7, p.36]{F1}.
The extension of this formula to  graph directed constructions was studied by
Mauldin and Williams \cite{MW}. That extension deals with a finite number of graph directed sets obtained from similarity transformations. In fact, the Hausdorff dimension of a union of a finite number of graph directed sets (or sofic affine-invariant sets)  has been studied extensively. As for the non-self-similar case, McMullen gave a dimension formula
for integral self-affine sets generated by $2\times 2$ diagonal matrices and special
integer digit sets \cite{M}.  McMullen's formula was extended to sofic affine-invariant sets (generated by diagonal matrices again) by Kenyon and Peres \cite{KP}. More general integer digit sets were studied in \cite{HLR} for the same type of matrices.

In \cite{KK2},
we studied exceptional integral self-affine sets and the dimension bounds for them.
 In another  paper \cite{K1}, we  developed the fractal
perturbation (or deflection) method to handle the dimension problem for an integral self-affine set $F$,
which is generated by a $2\times 2  $ integer expanding matrix $T^{-1}$ and a finite set $A\subset \mathbb{Z}^2$ of
integer vectors so that $F=T(F+A)\in \mathbb{R}^2$. Later, this was extended to any integral self-affine set in $\mathbb{R}^n$; see \cite{K2}.

Our purpose here is to study ${\textrm{dim}}_H F$ for any
self-affine set (not necessarily an integral self-affine set). In particular, we target the dimension problem in the multiple-matrix case (i.e., all of the matrices $T_j$ in
(\ref{eqn1}) are not the same). In the literature, the study of dimension has mostly concentrated on contraction factors or singular values of $T_j$ ($1\leq j \leq q$). In contrast, we directly focus on diameters of certain covers of $F$ as follows.

Compared with other sets, it is easier to compute the diameters of polytopes or their unions or their set differences  etc. (for the notion of polytope, we refer to \cite{W},  \cite{Z}). That's why, we shall work with them. Our basic polytopes will  be parallelepipeds.  For any positive integer $r$, let $$J_r=\{\mathbf{j}=(j_1,j_2,...,j_r): \ 1\leq j_i \leq q \ \ {\rm for} \ \ 1\leq i \leq r \}$$ 
with $|\mathbf{j}|:=r$ is the \textit{length} of the multi-index  $\mathbf{j}=(j_1,j_2,...,j_r)$.
For  ${\mathbf{j}}\in J_r$, let $S_\mathbf{j}$ be the $r$-fold composition 
\begin{equation}\label{$r$-fold composition}
S_\mathbf{j}:=S_{j_1}\circ S_{j_2}\circ  \cdots \circ S_{j_r},
\end{equation}
where $S_{j_i}$ ($1\leq i \leq r$)
is as in
(\ref{IFS}).  To deal with the dimension problem, the main idea is to cover $F$ by certain regions   obtained from parallelepipeds (or parallelotopes in the terminology of Coxeter) so that no complicated theories arise. More specifically,  for a large enough 
positive integer $r_0$, we can choose an integral self-affine tile $\Gamma$ that  is an n-cube and satisfies
\begin{eqnarray}\label{containment}
 (i) \ F \subseteq \Gamma,  & & \quad \quad \quad (ii) \ S_\mathbf{j}(\Gamma) \subseteq  \Gamma  \ \quad \quad  (|\mathbf{j}|=r_0). 
\end{eqnarray}
%
%
%
%
%
%
%
\medskip

This will be shown in the next section. Variants of (i) or (ii) have been proved only in special cases (cf. \cite[Lemma 2, p. 1153]{HL2}, \cite[p. 394]{HLR}), but we deal with a more general case here. Consider   the powers  $$\mathcal{T}^r:=\{T_\mathbf{j}=:T_{j_1}\cdots T_{j_r} : \ 1\leq j_1,...,j_r\leq q\}$$ of $\mathcal{T}$ so that $F= \bigcup _{|\mathbf{j}| =r} S_{\mathbf{j}}(F)=F(\mathcal{T}^r,A_r)$ for some digit set $A_r$ with $q^r$ elements.
In view of (\ref{containment}), by resetting 
$\mathcal{T}$ to $\mathcal{T}^{r_0}$  and $A$ to $A_{r_0}$,  
we may assume that 
$(i) \ F \subseteq \Gamma,   \quad (ii) \ S_j(\Gamma) \subseteq  \Gamma  \ \quad  (1\leq j \leq q^{r_0})$
 \ without loss of generality. 
In particular, as the generating data for $\Gamma=F(T,C)$, we will use an expanding matrix of the form $T^{-1}=mI$  and a digit set like
$$C=a+c_0 \{ {\tiny (i_1, i_2, \cdots  i_n )^t \ : \   i_1, i_2, ...,  i_n\in \{0,1,...,m-1\} }\}, 
$$
where $I$ is the identity matrix, $m\geq 2$  is an integer,  
$a\in \mathbb{Z}^n$ and $c_0\in \mathbb{N}$. We know from the tiling theory that $\Gamma$ is a cube, which is an  integral self-affine tile in the terminology of the tiling theory. 
Note that  the arbitrarily small subsets $S_{\mathbf{j}}(\Gamma)$ of  the tile $\Gamma$ are  parallelepipeds  and we use them as follows. 
\medskip

 The property (ii) leads to $ \bigcup_{|\mathbf{j}|=r} S_{\mathbf{j}}(\Gamma) \underset{r\rightarrow\infty}{\longrightarrow} F$, see \cite[Theorem 2.6, p.30]{F1}. Define the sets 
\begin{equation}\label{basic level-$r$ parallelepiped}
 P_{\mathbf{j}}:=S_{\mathbf{j}}(\Gamma),   \quad  \quad \quad  \quad   \quad   \quad \mathscr{P}_r=\{ P_{\mathbf{j}} : \  \mathbf{j} \in J_r \}.
\end{equation}
 We may call each $P_{\mathbf{j}}$ (with $|\mathbf{j}|=r$) a \textit{basic level-$r$ parallelepiped for $F$}. As may be expected, $\#J_r$ denotes the number of elements in $J_r$. Then $\# \mathscr{P}_r=\#J_r=q^r$. Therefore, for each $r$,   properties (i) and (ii) imply that
  $\mathscr{P}_r$ is a finite covering of
$F$ by $q^r$ basic level-$r$ parallelepipeds in $\Gamma$.

To exclude the trivial cases, one of our assumptions is that $F$ is not a singleton so that the IFS $ \{ \ S_j(x)={T_j}(x+a_j) \ \}_{j=1}^q$ has at least two functions (i.e. $q\geq 2$) and $\mathrm{dim}_H F>0$ \cite{XYS}. Recall that 
\begin{equation}\label{partition}
 \mathcal{P}=\{\mathcal{P}_1,\mathcal{P}_2,...,\mathcal{P}_k \} \ \ \ \mathrm{with} \ \ \ k\geq 2
\end{equation}
is a partition of  $\mathscr{P}_r$ if
$\mathscr{P}_r=\bigcup_{i=1}^k \mathcal{P}_i$
and the  union is pairwise disjoint. For example, take $q=2$. In that case, if   we  abuse  the notation and represent the basic parallelepipeds 
$P_{\mathbf{j}}$ by their multi-indices $\mathbf{j}$, then $\mathscr{P}_2=J_2=\{11,12,21,22 \}$ and $ \mathcal{P}_1=\{11,12,22\}, \ \mathcal{P}_2=\{21\} $ form a partition  $\mathcal{P}=\{\mathcal{P}_1,\mathcal{P}_2 \}$ of $\mathscr{P}_2$.

To obtain  covers of $F$ by polytopes of varying diameters, we consider all possible
partitions of $\mathscr{P}_r$. Note that every partition $ \mathcal{P}$ contains at most $q^r=\#J_r$ elements, i.e., $k\leq q^r$. Clearly, the number of such partitions is finite and 
 at most $(q^r)^{q^r}-1$ by the multinomial theorem. 
Now for each  such partition,
we let
\begin{equation}\label{solid_region}
 Q_{i}:= \bigcup_{P_{\mathbf{j}}  \in \mathcal{P}_{i}} P_{\mathbf{j}}
\ \ \mathrm{for} \ \
\ i=1,2,,...,k.
\end{equation}
Then
$F\subseteq \bigcup_{i=1}^k  Q_{i} $, i.e. $\{Q_{i}: 1\leq i \leq k \}$ is a cover of $F$.
In general, $Q_{i}$ itself is not a parallelepiped; in $\mathbb{R}^3$, it is simply a solid polytope region,  which
is not necessarily a convex polytope.
In order for
 equation (\ref{dimension_sequence}) below to have a unique solution, we consider only those  $Q_{i}$ such that \begin{equation}\label{max_diameter}
 d_{\mathcal{P}}:=\underset{Q_{i}\in \mathcal{P}}{\max} \ \mathrm{diam}(Q_{i})<1.
 \end{equation}
If we choose each $\mathcal{P}_i$ to be a singleton consisting of one of the level-$r$ parallelepipeds $P_{\mathbf{j}}$, then the condition
$d_{\mathcal{P}}<1$ will be satisfied for all large enough $r$ because $\underset{{r\rightarrow  \infty}}{\lim}\mathrm{diam}(P_{\mathbf{j}})=0.$ Therefore, there exists an $r_0\in \mathbb{N}$ such that for each $r\geq r_0$, there is at least one partition $\mathcal{P}$ of $\mathscr{P}_r$
such that $d_{\mathcal{P}}<1$ and $F\subseteq \bigcup_{i=1}^k  Q_{i} $. 

Corresponding to each level-$r$ partition $\mathcal{P}$,
we define the set $\mathscr{Q}_{\mathcal{P}}$ to be the set of all
solid regions
$Q_{i}$ ($i=1,...,k$). 
Since we have only a finite number of partitions $\mathcal{P}$ of $\mathscr{P}_r$
for each $r\geq r_0$, we can define the following function  :

\begin{equation}\label{dimension_function_0}
m_r(s):= \min_{d_{\mathcal{P}}<1}
\sum_{Q_{i}\in \mathscr{Q}_{\mathcal{P}}} (\mathrm{diam}(Q_{i}))^{s},
\end{equation}
where   $s\geq 0$ and  $\min$  is over all partitions $\mathcal{P}$ of  $\mathscr{P}_r$  with maximum diameter $d_{\mathcal{P}}<1$. 
Here $m_r$ refers to the minimum function of level $r$.  We remark that these functions also depend on the tile $\Gamma$. 
Let $\{ s_r\}$ be the sequence given  by the solutions of 
\begin{equation}\label{dimension_sequence}
(m_r(s))^{1/r}=1
.
\end{equation}
We will see that each of these equations has exactly one solution. 
Since each $Q_{i}$ is a polytope, one can easily compute $\mathrm{diam}(Q_{i})$, $m_r(s)$  and 
$s_r$ for small $r$. 

Thus we can now
state our main results, which hold for all $F$ unlike the almost-sure results in the literature. 
%
%
%
Motivated by the work of Falconer \cite{F2} and others, we prove the following. 

\medskip

\begin{prop}\label{Main-Result}  Let $F =F(\mathcal{T},A)$ be a self-affine set. 

(a) Then the Hausdorff dimension $F$ is the unique solution of 
$$\underset{r \rightarrow \infty}{\limsup} \left (m_r(s) \right)^{1/r}=1.$$

(b) Further, 
we have
$$\mathrm{dim}_H F=\underset{r \rightarrow \infty}{\lim} \ s_r
.$$ 
%
%
%
%
\end{prop}

\medskip

The ``$\limsup$" in the theorem may be replaced by ``$\lim$" in specific cases, and especially for 
$s=\mathrm{dim}_H F$
see Section \ref{Proof}. Owing to Proposition \ref{Main-Result}, $m_r(s)$ may also be called \textit{a dimension function of level} $r$. 
For large $r$, the computation of $s_r$
 is by no means easy with an ordinary computer. Because the number of the partitions $\mathcal{P}$ of $\mathscr{P}_r$ is at least 
$2^{\# \mathscr{P}_r}$ and $\#\mathscr{P}_r=q^r$ grows exponentially. Hence so is the number of terms in the sum of (\ref{dimension_function_0}). 
For this reason, it is desirable to have an equation simpler than (\ref{dimension_sequence}) and  easier to solve. As a first attempt to reduce the 
heavy computation, 
we can do that only to give lower or upper bounds for the dimension. 
 For this purpose, let $\Delta_{\mathcal{P}}$ denote the average diameter of a partition 
 $\mathcal{P}$ of $\mathscr{P}_r$ (i.e., the arithmetic mean of the $\mathrm{diam}(Q_i)$, where $Q_i\in \mathscr{Q}_{\mathcal{P}}$).  Then define the function 
 \begin{equation*}\label{}
\textsf{m}_r(t):= \min_{d_{\mathcal{P}}<1}  \ (\#\mathcal{P}) (\Delta_{\mathcal{P}})^{t} ,
\end{equation*}
where  $t\geq 0$.  

Since every  partition $\mathcal{P}$ in (\ref{partition}) is dependent on $r$
(more precisely, it depends on  $\mathscr{P}_r$), \
we may relabel it by $\mathcal{P}^r$  for convenience. 
 Let  $t_r$ be the solution of $(\textsf{m}_r(t))^{1/r}=1$, i.e., $(\textsf{m}_r(t_r))^{1/r}=1.$  Then it is not hard to see that 
 $t_r=\underset{d_{\mathcal{P}^r}<1}{\min} \frac{-\log (\#\mathcal{P}^r)}{\log (\Delta_{\mathcal{P}^r})}$, see Section \ref{Computational Complexity}. That reminds us of  the Minkowski (box counting) dimension formula and $t_r$ easier to compute than the solution  $s_r$  of (\ref{dimension_sequence}).

\medskip

\begin{prop}\label{Main-Result_2} 
For any self-affine set $F =F(\mathcal{T},A)$, let $d\geq 0$ be the unique number satisfying
$$\underset{r \rightarrow \infty}{\limsup} \left (\textsf{m}_r(t) \right)^{1/r}=1.$$
Then, 
$d=\underset{r \rightarrow \infty}{\lim} \ t_r. 
$
Further,     we have 
 $$ (a)  \ \ d \leq \mathrm{dim}_H F
\ \quad  \mathrm{if} \ \ 
 1<\mathrm{dim}_H F,   \quad  \quad  \quad  \quad   \ \     (b) \ \  \mathrm{dim}_H F\leq d  \quad  \mathrm{if}  \ \ 
 \mathrm{dim}_H F<1.$$  
\end{prop}

\bigskip

Let   $\sigma_n$ and $\sigma_1<1$ be the smallest and the largest singular values of the matrices in $\mathcal{T}$. We may assume that $\sigma_1\mathrm{diam}(\Gamma)< 1$ by rescaling $\Gamma$ and $F$. Then, concerning the checking inequalities     $1< \mathrm{dim}_H F$ \ or \ $\mathrm{dim}_H F<1$ in the proposition,
 we mention that   
there exist 
well-known bounds like the singular value dimensions \cite{F2}.
 
  Let  $\mathcal{P}_m^r$ denote the partition such that
 $ (\#\mathcal{P}^r_m) (\Delta_{\mathcal{P}^r_m})^{t} =\textsf{m}_r(t)=\underset{d_{\mathcal{P}^r}<1}{\min}  \ (\#\mathcal{P}^r) (\Delta_{\mathcal{P}^r})^{t}.$  By Proposition \ref{Main-Result_2}, it follows that 
$$d=\underset{r \rightarrow \infty}{\lim} \ t_r=\underset{r \rightarrow \infty}{\limsup} \frac{-\log (\#\mathcal{P}^r_m)}{\log (\Delta_{\mathcal{P}^r_m})}=\underset{r \rightarrow \infty}{\overline{\lim}} \frac{-\log (\#\mathcal{P}^r_m)}{\log (\Delta_{\mathcal{P}^r_m})}.$$
Notice that the expression on the rightmost side is very reminiscent of the upper box dimension formula. However, it is a lower bound when 
$1<\mathrm{dim}_H F$. 
This is unlike the upper box dimension $\overline{\mathrm{dim}}_B F$ of $F$, 
which is an upper bound for $\mathrm{dim}_H F$.
But the large number of partitions to find $\mathcal{P}_m^r$ for large $r$ remains as a problem for computational scientists. We believe that super computing or quantum computing tools would be helpful for such a computation. Concerning
 this issue, we have some theoretical remarks in which we propose alternative approaches that may speed up the convergence.

As the second attempt to reduce the computational complexity, we have the following.  This time, we will use only one partition at each level $r$. For a constant $c>0$, let $\mathcal{P}_c=c \ \mathcal{P}$, where  $\mathcal{P}$ is partition of $\mathscr{P}_r$. Then $\mathcal{P}_c$ is a partition of $c\mathscr{P}_r$. In that case,  
      $c \ Q_{i}\subseteq c \ \Gamma$ for all polytopes $Q_{i}$ so that $d_{\mathcal{P}_c}<1$ for all partitions $\mathcal{P}$ if we assume that $ \mathrm{diam}(c \ \Gamma)<1$.       
      This change defines a new sequence $\{d_r(c)\}$
      described below. 
Let $\mathcal{P}_{o_{_1}}$ be the \textit{obvious partition} of $\mathscr{P}_1$, that is,  
\begin{equation*}
\mathcal{P}_{o_{_1}}:=\{ \{P_{j} \} :  j\in \{1,2,...,q \} \},
\end{equation*} \normalsize 
where $P_{j}=S_{j}(\Gamma)$ are the basic level-$1$ parallelepipeds as above.  

 We now consider a specific partition of  $\mathscr{P}_r$. 
It is a   partition of level $r$ and denote it by $\mathcal{P}_{d_{_r}}$ to mean the dimension partition of $\mathscr{P}_r$. Define the \textit{dimension partition} of $\mathscr{P}_r$ of level $r$ by
\begin{equation*}
\mathcal{P}_{d_{_1}}:=\mathcal{P}_{o_{_1}} \quad  \quad \mathrm{and} \quad \quad 
\mathcal{P}_{d_{_r}}:=\left\{ \left\{ Q^r_{j}=\underset{|\mathbf{j}|=r-1 }{\bigcup} P_{j\mathbf{j}} \right\} :  j\in \{1,2,...,q\} \   \right\} \quad \mathrm{for} \quad r\geq 2,
\end{equation*} \normalsize 
where $P_{j\mathbf{j}}=S_{j\mathbf{j}}(\Gamma)$ are  basic level-$r$ parallelepipeds.
Let 
$$ f_r(s):=\left(\underset{ Q^r_{j}\in \mathcal{P}_{d_{_r}} }{\sum}  (\mathrm{diam}(c \ Q^r_{j}))^{s}\right)^{1/r}.  
$$
%
%
%

\begin{prop}\label{Main-Result_3} 
Let $F$ be a self-affine set.  
Assume that $\mathrm{diam}(\Gamma)<1$ and  $\mathrm{diam}(c \ \Gamma)=c\ \mathrm{diam}(\Gamma)<1$.
Then $\underset{c\rightarrow 0^+}{\lim} \ \left(\underset{r\rightarrow \infty}{\lim}\ d_{r}(c) \right)=\mathrm{dim}_H F,$ \ where 
  $ f_r(d_{r}(c))=1$. 
 \end{prop}
 
As we shall see, the sequence $\{d_r(c)\}$ is eventually monotonic. That allows one to use time series analysis efficiently for the estimation of the limit   $ \underset{r\rightarrow \infty}{\lim}\ d_{r}(c).$ Then it remains to pick small values of $c$ for 
better precision.

 As for the organization of the paper, we prove some basic results in
 Section \ref{Preliminaries}.
Section \ref{Proof}
consists in proving Proposition \ref{Main-Result}.
Section \ref{Reduction} contains upper and lower bounds for $\mathrm{dim}_H F$ with respect to $t_r$ or $d$ (Proposition \ref{Main-Result_2}). 
%
%
%
%
%
In Section \ref{Computational Complexity}, we present alternative dimension sequences which may help to speed up the convergence and to handle the computational complexity. In particular, we prove Proposition \ref{Main-Result_3}. 

\section{Preliminaries}\label{Preliminaries}

In the sequel, we shall study IFSs involving affine maps that are not necessarily similarities. To
estimate the dimension of an arbitrary self-affine set $F$,
we need  to use 
regions obtained from an n-cube  $\Gamma \supseteq F$ and the IFS $\{ S_j(x)\}_{j=1}^q$ in (\ref{IFS}), which defines $F$.
The existence of a tile $\Gamma$ satisfying this inclusion is well-known cf. \cite[Lemma 2, p. 1153]{HL2}. However, if require that $\Gamma$ satisfy 
one more condition, we need more work as follows. 

Let $\lambda(\mathcal{T})$ be the joint spectral radius of a finite set ${\mathcal{T}}=\{T_1,... , T_q \}\subset  M_n({\Bbb R})$ of  matrices and  
$ S_{\mathbf{j}}$ be as in (\ref{$r$-fold composition}). We also write 
$\mathcal{T}^r=\{T_\mathbf{j}=T_{j_1}\cdots T_{j_r} : \ 1\leq j_1,...,j_r\leq q\}$ as before. For a self-affine set $F=F(\mathcal{T},A)$, by iterating 
$F = \bigcup _{j =1}^q T_j(F + a_j)=\bigcup _{j =1}^q S_j(F)$ in (\ref{eqn1}) $r-1$ times, we clearly have 
\begin{equation*}\label{eqn11}
F = \bigcup _{|\mathbf{j}| =r} S_{\mathbf{j}}(F).
\end{equation*}
for every $r$.
In other words, $F$ is also an invariant set for the affine iterated function system 
$\{ S_{\mathbf{j}} : \ |\mathbf{j}|=r  \}$ and $F=F(\mathcal{T}^r,A_r)$ for some digit set $A_r$ for every $r$ ($\#A_r=q^r$).
\bigskip


\begin{lemma}\label{graph-tile2}
  Let $F=F(\mathcal{T},A)$ be a self-affine set. 
Then there exists a positive integer $r_0$ such that for each  $r\geq r_0$, there is  an auxiliary integral self-affine tile $ { \Gamma }=F(T,C)$ (depending on $r$)  satisfying  $F=F(\mathcal{T}^r,A_r)\subset  { \Gamma }$
and 
 $S_{\mathbf{j}}(\Gamma) \subseteq  \Gamma$ for every $\mathbf{j}$ with $|\mathbf{j}|=r$. 
Thus
\begin{equation*}
 \bigcup_{|\mathbf{j}|=k\textsf{r}} S_{\mathbf{j}}(\Gamma)\underset{k\rightarrow\infty}{\longrightarrow} F,
\end{equation*}
where $\mathbf{j}$ is a multi-index as defined in the previous section.
\end{lemma}

%
%

\begin{pf} We outline 
a proof  for clarity. In fact, the  proof that will be presented holds for other integral self-affine tiles,  
 but we choose a simple tile here.  Preferably, one singles out a tile
with minimal diameter and with the properties in Lemma \ref{graph-tile2}. Shortly, we will take a dilation of the minimal  cube $[-1,1]^n$ that contains the unit sphere $\textsf{C}$ centered at the origin.  But it should maintain the condition  $S_{\mathbf{j}}(\Gamma) \subseteq  \Gamma$, which is not clear yet. 

Let $||T_\mathbf{j}||_{_2}$ denote the 2-norm of $T_\mathbf{j}$ induced by the Euclidean distance on $\mathbb{R}^n$. In our definition of a self-affine set, we have $ \lambda(\mathcal{T})<1$. 
By Remark 3.2-(iii) in \cite{KK1},  if choose a number $\eta$ with $ \lambda(\mathcal{T})<\eta<1 $, then there is a constant $\textsf{c}>0$ such that 
$$
||\mathcal{T}^{r}||:=\max \{||T_\mathbf{j}||_{_2}: |\mathbf{j}|=r\}\leq \textsf{c}\eta^r  \quad \quad \ \mathrm{for \ all} \ r\in \mathbb{N}.$$ 
 Let 
$\sigma_{r1}\geq \sigma_{r2}\geq  \cdots \geq \sigma_{r,nq^r}$ be the singular values of all of  the matrices in $\mathcal{T}^{r}$. By the properties of singular values, $||T_\mathbf{j}||_{_2}$ is equal to the maximum singular value of $T_\mathbf{j}$.  Then, 
we intuitively see that a dilation of $\Gamma=[-1,1]^n$ satisfies $S_{\mathbf{j}}(c [-1,1]^n) \subseteq  c [-1,1]^n$ for some constant $c>0$ : 

To make the things more explicit, consider the cube $[-1,1]^n$. 

(i) Since $F\subset\mathbb{R}^n$ is compact, it is bounded, i.e., there is a positive integer $c$ such that  $|x|\leq c$ for every $x\in F$. Then, 
$\Gamma:=c[-1,1]^n\supseteq c  \textsf{C} \supseteq F$. In particular, we can choose $c$ so that $c\geq \textsf{c}$.
Then 
there is an integer $r_0$ such that $||T_\mathbf{j}||_{_2}\leq \sigma_{r1}=||\mathcal{T}^{r}||\leq \textsf{c}\eta^r \leq c \eta^r<1$ for $r\geq r_0$ and all $\mathbf{j}$ with length $r$.

(ii) As explained before the lemma, we can write $F=F(\mathcal{T}^r,A_r)$ for some digit set $A_r$ for every $r$. 
As mentioned above, the maximum singular value of 
$\mathcal{T}^r$ satisfies  $||T_\mathbf{j}||_{_2}\leq \sigma_{r1}\leq c\eta^r<1$ for $r\geq r_0$. 
Then for all large enough $r$, we have 
$$\sigma_{r1} (\sqrt{n}+1) \leq c\eta^r(\sqrt{n}+1)=\eta^{r-r_0}(\sqrt{n}+1)c\eta^{r_0}< \eta^{r-r_0}(\sqrt{n}+1)<1$$ because $\eta<1$.  
Let 
$a=\underset{a_\mathbf{j}\in A_r}{\max} |a_\mathbf{j}|$. For each $r$, we can choose  $c$  large enough (depending on $r$) so that $a\leq c$.
Then 
$$|S_\mathbf{j}(x)|=|T_\mathbf{j}(x+a_\mathbf{j})|\leq ||T_{\mathbf{j}}||_{_2}(\sqrt{n}c+a)\leq \sigma_{r1}(\sqrt{n}c+a)\leq c\sigma_{r1}(\sqrt{n}+1)<c$$ for 
every $\mathbf{j}$ with $|\mathbf{j}|=r\geq r_0$. 
That means $S_\mathbf{j}(x)\in c\textsf{C} \subseteq c[-1,1]^n=\Gamma$ for $x\in \Gamma$. Thus,  $S_\mathbf{j}(\Gamma)\subseteq\Gamma$.


It is well known that the property $S_\mathbf{j}(\Gamma) \subseteq  \Gamma$ implies the  stated convergence (see \cite{F1}). 

To compare this lemma with  other papers \cite[Lemma 2, p. 1153]{HL2}, \cite[p. 394]{HLR}, we can express $\Gamma$ as an integral self affine tile as stated in the introduction : 
The cube $[0,1]^n$ may be viewed as the attractor of the affine IFS $\{ {T}(x+d_j)  \}_{j=1}^{2^n},$
where $T^{-1}=2I$ and $$d_j\in D:= \{ {\tiny (i_1, i_2, \cdots  i_n )^t \ : \   i_1, i_2, ...,  i_n\in \{0,1\} }\}.$$  
Hence 
$F(T,D)$ is the unit n-cube in the first orthant, with one vertex at  the origin. Let $d_0=(1,1,...,1)^t$.  Then $$[-1,1]^n=[0,2]^n-d_0=2[0,1]^n-d_0,$$ is the attractor of 
\footnotesize $$ \{ {T}(x+d_j)  \}_{j=1}^{2^n}, \  \mathrm{where} \ d_j\in 2D-d_0= \{ {\tiny (i_1, i_2, \cdots  i_n )^t \ : \   i_1, i_2, ...,  i_n\in \{-1,1\}=2\{0,1\}-1 }\}.$$ \normalsize
That is, $[-1,1]^n=F(T,2D-d_0).$ Setting $a:=-cd_0$, $c_0:=2c$, $C:=a+c_0D$, we see that 
 $$\Gamma =   c[-1,1]^n=cF(T,2D-d_0)=F(T,c(2D-d_0))=F(T,C).$$

\end{pf}

\begin{remark}  {\rm
Suppose that
$$T_1^{-1}=\tiny \begin{bmatrix}
   0 & 2  \\
   1 &  0
\end{bmatrix}, \ \ \ \
T_2^{-1}=\tiny \begin{bmatrix}
   0 & -3  \\
   1 & 1
\end{bmatrix},
\ \ \ A=\{a_1=(0,0)^t, \ a_2=(0,1)^t \}$$
and
$\mathcal{\mathcal{T}}=\{T_1, T_2 \}$. Note that $T_1^{-1}$ has real eigenvalues with absolute value $\sqrt{2}$ and
$T_2^{-1}$ has non-real eigenvalues with absolute value $\approx 1.73205$. 
Thus, we see that $T_1, T_2$ are non-conjugate (not similar) matrices. 
For the above data, $F=F(\mathcal{T},A)$ is depicted in Figure \ref{figure_0_Python}.

\begin{figure}[!hbt]
\centering
\scalebox{0.5}{\includegraphics*{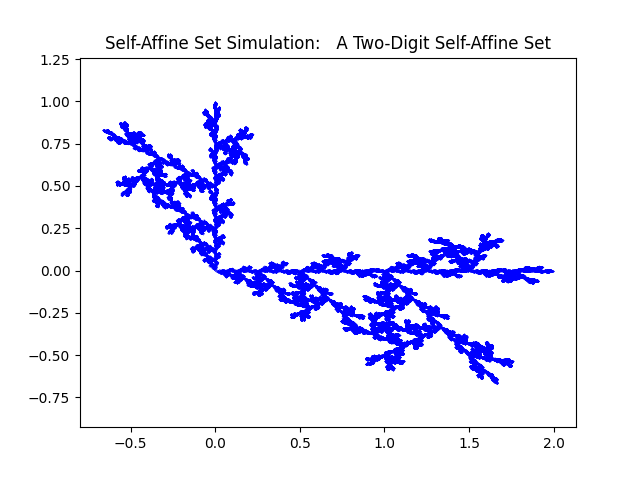}}
\caption{ 
}\label{figure_0_Python}
\end{figure}



To approximate the Hausdorff dimension of $F$, we need an auxiliary tile $\Gamma$, a solid square for this example. For that, 
we require that the properties in Lemma \ref{graph-tile2} be met. 

\bigskip 

\textit{Conditions in Lemma \ref{graph-tile2}}: Let 
$S_1(x)=T_1(x+a_1), \quad S_2(x)=T_2(x+a_2)$.  But $T_2$ has one singular value greater than 1. In order to approximate $F$ by a tile $\Gamma$ satisfying $S_1(\Gamma)\subseteq \Gamma, \ S_2(\Gamma)\subseteq \Gamma$, we need singular values less than $1$ by the proof of Lemma \ref{graph-tile2} and hence we cannot use the above data. By the lemma, we know that another power of  $\mathcal{\mathcal{T}}$ has matrices with such singular values because $T_1^{-1}, T_2^{-1}$ are expanding matrices.  By computation, we see that $\mathcal{\mathcal{T}}^2$ works and  $F=F(\mathcal{T}^2,A_2)$ can also be viewed as a self-affine set with four digits (or four pieces).  
\hfill $\Box$}

\end{remark}

\bigskip


\begin{lemma}\label{dimension sequences}   Let $m_r(s)$ be the function  defined in (\ref{dimension_function_0}). Then, for every $r\geq r_0$,

 (i)  $m_r(s)$
 is continuous and strictly decreasing in $s$,

 (ii) there is a
  unique
number     $s_r>0$
such that $m_r(s_r)=1.$
\end{lemma}

\begin{pf}  Assume that (the maximum diameter) $d_{\mathcal{P}}<1$ for a partition $\mathcal{P}$ of  $\mathscr{P}_r$. Let

\begin{equation}\label{f_P}
 f_{\mathcal{P}}(s):=\sum_{Q_i\in \mathscr{Q}_{\mathcal{P}}} (\mathrm{diam}(Q_i))^{s} \quad \quad \quad (1\leq i \leq k).
\end{equation}

(i) 
\begin{itemize}
  \item \textit{Continuity} :  Since
  $f_{\mathcal{P}}(s)$ is a finite sum of exponential functions, it is continuous for each $\mathcal{P}$. We know that the minimum function of a finite number of continuous functions is continuous. Since the number of partitions $\mathcal{P}$ of $\mathscr{P}_r$ 
  is finite,  the function $m_r(s)=\underset{d_{\mathcal{P}}<1}{\min} \ f_{\mathcal{P}}(s)$ is continuous too.
  
  \item \textit{Monotonicity} :  The condition $d_{\mathcal{P}}<1$ implies that each exponential function $(\mathrm{diam}(Q_i))^{s}$ is strictly decreasing. Hence, so is the
  function $f_{\mathcal{P}}(s)$. For $s_2>s_1$, we then get $$f_{\mathcal{P}}(s_1) > f_{\mathcal{P}}(s_2) \geq \underset{d_{\mathcal{P}}<1}{\min} \ f_{\mathcal{P}}(s_2)=m_r(s_2) $$
  for each $\mathcal{P}$ with $d_{\mathcal{P}}<1$. That gives $m_r(s_1)= \underset{d_{\mathcal{P}}<1}{\min} \ f_{\mathcal{P}}(s_1)>
  m_r(s_2).$
\end{itemize}

(ii) Note that we assume  $q>1$. Since we also assume that $k>1$ in (\ref{partition}) and (\ref{solid_region}),   we have $m_r(0)>1$. 
 Further, $m_r(s)<1$ for large $s$ because
\begin{equation}\label{d_p}
 \mathrm{diam}(Q_i) \leq d_{\mathcal{P}} \  \ \Rightarrow \  \ m_r(s)  \leq f_{\mathcal{P}}(s) \leq k (d_{\mathcal{P}} )^{s} \leq q^r (d_{\mathcal{P}} )^{s}
\end{equation}
 and $d_{\mathcal{P}}<1.$ That yields a unique number $s_r$ with $m_r(s_r)=1$ by part (i) and the intermediate value theorem.
 \end{pf}

\bigskip

 Since each  partition $\mathcal{P}$ in (\ref{partition}), the polytope $ Q_i$  in (\ref{solid_region}), the maximum diameter $d_{\mathcal{P}}$ of the function $m_r(s)$ in (\ref{dimension_function_0}) depend on $r$
(more precisely, they depend on  $\mathscr{P}_r$), \
we may relabel them
by $\mathcal{P}^r$,  $Q^r_i$  and  $d_{\mathcal{P}}^r$ for convenience. In fact, they also depend on the tile $\Gamma$, and more generally, we may replace $\Gamma$  by any nonempty compact set $K\supseteq F$ with $S_j(K)\subseteq K$ and
write $\mathcal{P}^r(K)$, $ Q_i^r(K)$, $m_r(s,K)$ to stress the dependence on $K$. Keep in mind that for each $r$ and $K$, $m_r(s,K)$ is a function of $s\in [0,\infty)$ actually.
But in this general case, $ Q_i^r(K)$ is not  necessarily a polytope.

\begin{lemma}\label{dimension sequence_limit} Let $\Gamma$ be a tile as in the proof of Lemma \ref{graph-tile2} so that $F, \  S_j(\Gamma)\subseteq \Gamma$, where $S_j$ is as in (\ref{IFS}). Let $m_r(s,\Gamma)=m_r(s)$
be the function
 in (\ref{dimension_function_0}).  Then
  $\underset{r \rightarrow \infty}{\limsup} \left (m_r(s,\Gamma) \right)^{1/r}$ exists for each $s\geq 0.$ The function defined by $$f(s):=\underset{r \rightarrow \infty}{\limsup} \left (m_r(s,\Gamma) \right)^{1/r}$$  is continuous and strictly decreasing in $s$. Therefore,  there is a unique number $\delta>0$ such that $f(\delta)=1.$
\end{lemma}

\begin{pf}  We use an almost elementary known argument, which is modified into our setting here.
Fix $s\geq 0$ and a partition $\mathcal{P}^r(\Gamma)=\mathcal{P}$ of $\mathscr{P}_r$ arbitrarily. By definition (\ref{basic level-$r$ parallelepiped}), we have 
 $P_{\mathbf{j}}=S_{\mathbf{j}}(\Gamma)$.  The hypothesis  $S_j(\Gamma)\subseteq \Gamma$ of the lemma implies that $P_{\mathbf{j}}=S_{\mathbf{j}}(\Gamma)\subseteq \Gamma$ ($|\mathbf{j}|=r$). This in turn gives $\mathrm{diam}( Q_i^r(\Gamma)) \leq  \mathrm{diam}(\Gamma)$  because for every $i$,  the polytope $Q_i^r(\Gamma)\in\mathscr{Q}_{\mathcal{P}^r(\Gamma)}$ is a union of at most $q^r$ basic parallelepipeds $P_\mathbf{j}(\Gamma)$.
Thus  $$d_{\mathcal{P}}=\max_{Q_i^r} \ \mathrm{diam}( Q_i^r(\Gamma)) \leq  \mathrm{diam}(\Gamma).$$ Then the existence of $\underset{r \rightarrow \infty}{\limsup} \left (m_r(s,\Gamma) \right)^{1/r}$ immediately follows from  
the inequality (\ref{d_p}) (by the existence, we mean $f(s)<\infty$ or $f(s)\in \mathbb{R}$, i.e. f is well defined).

By Remark 3.2-(iii) in \cite{KK1},  for $ \lambda(\mathcal{T})<\eta<1 $, there is a constant $c>0$ such that $||\mathcal{T}^{r}||:=\max \{||T_\mathbf{j}||: |\mathbf{j}|=r\}\leq c\eta^r$. 
Let $h>0$ be a real number.  Then for the sums in (\ref{dimension_function_0}), we have

 \begin{eqnarray*}
   \underset{d_{\mathcal{P}}<1}{\sum_{Q_i^{r}(\Gamma)\in \mathscr{Q}_{\mathcal{P}}}} (\mathrm{diam}(Q_i^{r}(\Gamma)))^{s+h} &=&  \underset{d_{\mathcal{P}}<1}{\sum_{Q_i^{r}(\Gamma)\in \mathscr{Q}_{\mathcal{P}}}} (\mathrm{diam}(Q_i^{r}(\Gamma)))^{s} (\mathrm{diam}(Q_i^{r}(\Gamma)))^{h} \\
    & \leq &   (c \ \mathrm{diam}(\Gamma))^h  \eta^{hr} \left(\underset{d_{\mathcal{P}}<1}{\sum_{Q_i^{r}(\Gamma)\in \mathscr{Q}_{\mathcal{P}}}} (\mathrm{diam}(Q_i^{r}(\Gamma)))^{s}\right).
 \end{eqnarray*}
 Let $\lambda(\mathcal{T}^{-1})$ be the joint spectral radius of the set $\mathcal{T}^{-1}=\{T^{-1}_1,T^{-1}_2,\ldots , T^{-1}_q\}$ and $\xi$ be a number with $\lambda(\mathcal{T}^{-1})<\xi$ so that $||\mathcal{T}^{-r}||\leq c'\xi^r$ for some constant $c'>0$. By  \cite[Theorem 2, p. 370]{L},  we know that $\frac{||x||}{||T_{\mathbf{j}}^{-1}||}\leq ||T_{\mathbf{j}}x||, \ \ x\in \mathbb{R}^n, \ \ |\mathbf{j}|=r.$
 Then, we similarly get $$(c_1 \mathrm{diam}(\Gamma))^h \xi^{-hr} \left(\underset{d_{\mathcal{P}}<1}{\sum_{Q_i^{r}(\Gamma)\in \mathscr{Q}_{\mathcal{P}}}} (\mathrm{diam}(Q_i^{r}(\Gamma)))^{s}\right)\leq \underset{d_{\mathcal{P}}<1}{\sum_{Q_i^{r}(\Gamma)\in \mathscr{Q}_{\mathcal{P}}}} (\mathrm{diam}(Q_i^{r}(\Gamma)))^{s+h},$$
 for some  constant $c_1$.
 That gives

 \begin{eqnarray*}
 \xi^{-h} f(s) & = & \underset{r \rightarrow \infty}{\limsup} \  \xi^{-h}((c_1 \mathrm{diam}(\Gamma))^{h/r}(m_r(s,\Gamma))^{1/r} \leq \underset{r \rightarrow \infty}{\limsup} \  \left( m_r(s+h,\Gamma) \right)^{1/r} =f(s+h)  \\
   & \leq & \underset{r \rightarrow \infty}{\limsup} \ \eta^{h}((c \ \mathrm{diam}(\Gamma))^{h/r}(m_r(s,\Gamma))^{1/r} = \eta^{h}f(s). \\
\end{eqnarray*}
This shows that $f$ is strictly decreasing in $s$ because $\eta<1$. It is continuous since for $h<0$, we have similar but reversed inequalities, which gives $\underset{h \rightarrow 0}{\lim}f(s+h)= f(s)$. 

Also $m_r(0)\geq 2$ for each $r$ so that $f(0)\geq 1.$ On the other hand, $f(s+h)   \leq  \eta^{h}f(s)$ shows that $f(h)=f(0+h)   \leq  \eta^{h} f(0)<1$ for large $h$. Then, there is a unique number $\delta>0$ such that $f(\delta)=1.$
\end{pf}

\bigskip

\begin{remark}\label{limit} \rm{ 
We will see that
the number $\delta$ in Lemma \ref{dimension sequence_limit} is equal to the Hausdorff dimension of $F.$ 
Since we don't know the geometry of $F$  initially, it is not easy to compute $\mathrm{diam}( Q_i^r(F))$. Hence, we do not choose $K=F$ and it is more appropriate to use $\mathrm{diam}( Q_i^r(\Gamma))$ for computation. That is why, we prefer to choose $K=\Gamma$ and state the above lemma for $K=\Gamma$.}

\end{remark}

\bigskip

We mention that the ``$\limsup$" in Lemma \ref{dimension sequence_limit} 
may be replaced by ``$\lim$" in certain cases like the following.

\begin{lemma}\label{existence_limit_3} 
Let  $\Gamma$ be as before and let $r_0$ be a  number (like  in (\ref{containment})) so that  $F=F(\mathcal{T},A)=F(\mathcal{T}^{r_0},A_{r_0})$ and $\mathcal{T}^{r_0}$ has singular values $\sigma_n\leq \cdots \leq \sigma_2\leq \sigma_1<1$. 
Then the  limit  $\underset{r \rightarrow \infty}{\lim}  \left(m_r(s,\Gamma) \right)^{1/r}$ exists  for any positive number $s$ and $\Gamma$ satisfying   $ m_r(s,\Gamma) \geq 1$  eventually, i.e. for all large  $r$. 
%
%
 \end{lemma}

\begin{pf} 
  We  prove that for fixed $s$, $\left(m_r(s,\Gamma) \right)^{1/r}$ is 
non-increasing in $r$
under the assumptions of the proposition. To show  this assertion,
it is enough to observe that when $ r_1\leq r_2$, for each polytope  $Q_i^{r_1} $ associated with a partition $\mathcal{P}^{r_1}$, there is a  partition $\mathcal{P}^{r_2}$ (with $\#\mathcal{P}^{r_2}=\#\mathcal{P}^{r_1}$) and a polytope 
$Q_i^{r_2}$
associated   with $\mathcal{P}^{r_2}$ so that 
$Q_i^{r_2} \subseteq Q_i^{r_1}$ giving $(\mathrm{diam}(Q_i^{r_2}))^s \leq (\mathrm{diam}(Q_i^{r_1}))^s$. This is because of (\ref{containment}) again : 

\quad $Q_i^{r_1} $ is a finite union of certain basic level-$r_1$ parallepipeds $P_{\mathbf{j}}(\Gamma)\in \mathscr{P}_{r_1}$, i.e. $Q_i^{r_1} =\bigcup P_{\mathbf{j}}(\Gamma)$. 
 Then if  $P_{\mathbf{j}}(\Gamma)$ is such a parallelepiped, then $\bigcup_{j=1}^q  P_{\mathbf{j}j}(\Gamma)\subseteq P_{\mathbf{j}}(\Gamma)$ by (\ref{containment}) and 
 $ P_{\mathbf{j}j}(\Gamma)\in  \mathscr{P}_{r_1+1}$, where $\mathbf{j}j$ is obtained  by  concatenating the indices $\mathbf{j}$ of length $r_1$ and $j$. Thus 
  \begin{equation}\label{non-increasing_diameter}
 Q_i^{r_1+1}:=\bigcup_{\mathbf{j}} \bigcup_{j=1}^q  P_{\mathbf{j}j}(\Gamma) \subseteq \bigcup_{\mathbf{j}} P_{\mathbf{j}}(\Gamma)=Q_i^{r_1}
  \end{equation}
 for some partition $\mathcal{P}^{r_1+1}$ and a polytope 
 $Q_i^{r_1+1}$ obtained from $\mathcal{P}^{r_1+1}$ as in the introduction. Proceeding in the same way, the result follows by induction. 

  Therefore, 
$ r_1\leq r_2   $  implies  $(\mathrm{diam}(Q_i^{r_2}))^s \leq (\mathrm{diam}(Q_i^{r_1}))^s$ and this in turn gives  
 \begin{equation}\label{non-increasing_m(r)}
 r_1\leq r_2 \quad  \quad  \Longrightarrow   \quad   \quad  m_{r_2}(s,\Gamma) \leq  m_{r_1}(s,\Gamma),
 \end{equation}
  i.e. for each $s$, the  sequence $m_{r}(s,\Gamma)$ is non-increasing in $r$. 
In particular, \begin{equation}\label{non-increasing}
                 (m_{r+1}(s))^{1/r}\leq (m_{r}(s,\Gamma))^{1/r}.
               \end{equation} 
 Hence, if $1\leq m_r(s,\Gamma)$ for all large $r$, then we have   
$$(m_{r+1}(s,\Gamma))^{1/(r+1)}\leq (m_{r+1}(s,\Gamma))^{1/r}\leq (m_{r}(s,\Gamma))^{1/r}$$ by (\ref{non-increasing}). 
Being non-increasing and bounded below by $0$, then the sequence  $\{(m_{r}(s,\Gamma))^{1/r}\}$ converges.                                
\end{pf}

\section{The Proof of Proposition \ref{Main-Result}}\label{Proof}

We next relate the number $\delta$ in Lemma \ref{dimension sequence_limit} to the Hausdorff dimension of $F$. Recall the definition of the Hausdorff measure \cite{F1}. Let $s\geq 0$ and $E\subseteq \mathbb{R}^n$. For every $\epsilon >0$, define 
$$\mathcal{H}_{\epsilon}^s(E):=\inf \left\{ \sum_{i=1}^{\infty}(\mathrm{diam}(U_i))^s:  \{ U_i\} \ \mathrm{is \ a \ countable \ cover \ of \ E \ and } \ 0<\mathrm{diam}(U_i) \leq \epsilon \right\}.$$
Then the $s$-dimensional Hausdorff (outer) measure of $E$ is given by $\mathcal{H}^s(E):=\underset{\epsilon\rightarrow 0}{\lim}\mathcal{H}_{\epsilon}^s(E)$.

Now we restrict the Hausdorff measure $\mathcal{H}^s$ to $F$ and 
the covering sets $U_i$ of $ F$ to $Q^r_i(\Gamma)$ with possibly varying diameters depending on the value of $r$. 
Then define the following quantity: 
\begin{equation}\label{polytope_measure}
 \mu^s(F):=\underset{r\rightarrow \infty}{\lim} \ m_r(s,\Gamma),
\end{equation} which may be called the $s$-dimensional  \textit{(outer) polytope  measure} of $F$.
The limit exists because by property (ii) in (\ref{containment}), $m_r(s,\Gamma)$ is non-increasing in $r$, see (\ref{non-increasing_m(r)}). 

\begin{lemma}\label{Falconer} Let $ \mu^s$ be defined as in (\ref{polytope_measure}) and $\delta$ be the unique number  in Lemma \ref{dimension sequence_limit} so that
  $f(\delta)=\underset{r \rightarrow \infty}{\limsup}  \left(m_r(\delta,\Gamma) \right)^{1/r}=1.$
  Then $$\delta= \inf \ \{  s :    \mu^s (F)=0 \}=\sup \ \{  s :    \mu^s (F)=\infty \}
  .$$ 
\end{lemma}

\begin{pf}
 The proof is entirely analogous to the proof of Proposition 4.1 in \cite{F2} with ``$\lim$'' therein is replaced by ``$\limsup$''. For completeness, we outline the proof.

 Note that 
 $\delta= \inf \ \left\{ s : f(s)<1 \right\}= \inf \  \left\{ s : f(s)\leq 1 \right\}=\sup \  \left\{ s : f(s)>1 \right\}$ 
 because $f$ is continuous and strictly decreasing in $s$. We know from calculus that  
 $$f(s)<1 \Rightarrow \sum_{r\in \mathbb{N}}  m_r(s,\Gamma) <\infty  ;  \quad \quad  f(s)>1 \Rightarrow \sum_{r\in \mathbb{N}}  m_r(s,\Gamma) =\infty  $$
The former implication gives  $\{  s :   f(s)< 1 \}\subseteq   \left\{  s :   \sum_{r\in \mathbb{N}}  m_r(s,\Gamma) <\infty \right\}.$ Thus 
\begin{equation}\label{d_1}
 \inf \ \left\{  s :   \sum_{r\in \mathbb{N}}  m_r(s,\Gamma) <\infty \right\} \leq \delta
\end{equation}
 The latter implication gives  $ \sum_{r\in \mathbb{N}}  m_r(s,\Gamma) <\infty \Rightarrow f(s)\leq 1.$
That leads to  
\begin{equation}\label{d_2} \left\{  s :   \sum_{r\in \mathbb{N}}  m_r(s,\Gamma) <\infty \right\} \subseteq \{  s :   f(s)\leq 1 \}    
\Longrightarrow   \delta \leq \inf \  \left\{  s :   \sum_{r\in \mathbb{N}}  m_r(s,\Gamma) <\infty \right\}. 
\end{equation} 
Finally, $\delta = \inf \  \left\{  s :   \sum_{r\in \mathbb{N}}  m_r(s,\Gamma) <\infty \right\}$ by (\ref{d_1}) and (\ref{d_2}).

\bigskip 

On the other hand, $ \sum_{r\in \mathbb{N}}  m_r(s,\Gamma) <\infty \Longrightarrow \mu^s(F)=\underset{r\rightarrow \infty}{\lim} \ m_r(s,\Gamma)=0$.
Then 
\begin{equation}\label{d_3} 
\left\{  s :   \sum_{r\in \mathbb{N}}  m_r(s,\Gamma) <\infty \right\} \subseteq  \{  s :  \mu^s(F)=0 \} \Longrightarrow \inf \  \{  s :  \mu^s(F)=0 \}\leq \delta.
\end{equation} 
We now show the reverse inequality. Assume that $\mu^s(F)<1$. Then there exist $r_0\in \mathbb{N}$ such that $m_r(s,\Gamma)<1$ for $r\geq r_0.$ That yields 
$$f(s)=\underset{r \rightarrow \infty}{\limsup}  \left(m_r(s,\Gamma) \right)^{1/r}\leq 1  \Longrightarrow  \{  s :  \mu^s(F)=0 \} \subseteq  \{  s :   f(s)\leq 1 \} 
\Longrightarrow $$
\begin{equation}\label{d_4} \delta = \inf \  \{  s :   f(s)\leq 1 \} \leq  \inf \{  s :  \mu^s(F)=0 \}.
\end{equation}
By  (\ref{d_3}) and (\ref{d_4}), we have $\delta =   \inf \{  s :  \mu^s(F)=0 \}.$ 

\bigskip 

Similarly,  $\delta=\sup \ \{  s :    \mu^s (F)=\infty \}$ by a known argument again : Let $t < s$. By the definition in (\ref{dimension_function_0}), for each $r$,  we have 
\begin{eqnarray*}
m_r(t) & = & \min_{d_{\mathcal{P}}<1}\sum_{Q^r_{i}\in \mathscr{Q}_{\mathcal{P}}} (\mathrm{diam}(Q^r_{i}))^{t-s+s} \\
 &  \geq  & \left(\min_{Q^r_{i}\in \mathscr{Q}_{\mathcal{P}}} \mathrm{diam}(Q^r_{i})\right)^{t-s}\min_{d_{\mathcal{P}}<1} \sum_{Q^r_{i}\in \mathscr{Q}_{\mathcal{P}}} (\mathrm{diam}(Q^r_{i}))^{s}  \\
 &  =  & \left(\min_{Q^r_{i}\in \mathscr{Q}_{\mathcal{P}}} \mathrm{diam}(Q^r_{i})\right)^{t-s} m_r(s) \\
\end{eqnarray*}
Then 
$$\mu^s(F)=\underset{r \rightarrow \infty}{\lim} m_r(s)  > 0 \Longrightarrow \mu^t(F)=\underset{r\rightarrow \infty}{\lim} m_r(t)\geq  \underset{r\rightarrow \infty}{\lim} \left(\min_{Q^r_{i}\in \mathscr{Q}_{\mathcal{P}}} \mathrm{diam}(Q^r_{i})\right)^{t-s} m_r(s)=\infty $$ 
because $ \underset{r\rightarrow \infty}{\lim} \underset{Q^r_{i}\in \mathscr{Q}_{\mathcal{P}}}{\min} \mathrm{diam}(Q^r_{i})=0.$
Thus $\mu^s(F) > 0$ implies $\mu^t(F) =\infty $  if $t < s$. This leads to $\delta= \inf \ \{  s :    \mu^s (F)=0 \}=\sup \ \{  s :    \mu^s (F)=\infty \}.$
\end{pf}

\bigskip 

Let $\Gamma={ \Gamma }(T,C)=\Gamma(m^{-1} I,a+c_0D)$, where $m\geq 2,$ be the cube in
the proof of Lemma \ref{graph-tile2}.
For each $r$, we define the multi-index set
$$\Sigma_r=\left\{\mathbf{i}=(i_1,i_2,...,i_r): \ 1\leq  i_j \leq  N=\#C, \ \ j\in \{1,2,...,r\} \right\}.$$
For
$\mathbf{i}\in \Sigma_r$, we set
$c_{\mathbf{i}}=\Sigma_{j=1}^{r}T^{-(r-j)}c_{i_j}$.
Let

\begin{equation}\label{tilefunction}
\psi_{\mathbf{i}}( { \Gamma }) =T^{r}( { \Gamma } + c_{\mathbf{i}} ).
\end{equation}

Then we can cover $F$ by the pieces $C_\textbf{i}=\psi_{\textbf{i}}( \Gamma )$ (smaller n-cubes),  where ${\textbf{i}}\in \bigcup \Sigma_r$.
As before, we write $\mathrm{diam}(C_\textbf{i})$ for the diameter of the cube
$C_\textbf{i}$. For $s\geq 0$, let 



\begin{equation}\label{tilemeasure} \mathcal{T}_{\epsilon}^{s}(F)=\inf \bigg \{ \sum (\mathrm{diam}(C_{\mathbf{i}}))^{s} : \ \{C_{\mathbf{i}}\} \ \textrm{is a countable} \ \epsilon-\textrm{cover of } \ F  \textrm{ by n-cubes} \bigg \},
\end{equation}
where $\epsilon$-\textrm{cover} means $\mathrm{diam}(C_{\mathbf{i}})\leq \epsilon$. We denote the \textit{${s}-$dimensional  tile measure of $F$ with respect to $\Gamma$} by $\mathcal{T}^{s}(F)$ and  define it by
\begin{equation}\label{tilemeasure2}\mathcal{T}^{s}(F)=\lim_{\epsilon\rightarrow 0}\mathcal{T}_{\epsilon}^{s}(F)= \underset{\epsilon>0}{\sup} \ \mathcal{T}_{\epsilon}^{s}(F) .\end{equation}
Here $\mathcal{T}$ refers to  tile measure. Then we have
\begin{equation}\label{tiledimension}
\mathrm{dim}_H  F=\inf \ \{s : \mathcal{T}^{s}(F)=0\}= \sup \ \{s : \mathcal{T}^{s}(F)=\infty\}.
\end{equation}

\begin{prop}\label{dimension} \label{Theorem 1.1-(a)} \  
  For the unique number $\delta$ in Lemma \ref{dimension sequence_limit},  we have $\delta=\mathrm{dim}_H F.$
\end{prop}

\begin{pf} 
Let $\mathscr{H}^s (F)$ denote the $s$-dimensional Hausdorff measure of $F$. It is clear that $\mathscr{H}^s (F) \leq  \mu^s(F)$ since the sets 
$ Q_i^r(\Gamma)$ in the definition of $ \mu^s(F) $ form special covers of $F.$ Then 
$\{  s :   \mathscr{H}^s (F) =\infty \} \subseteq \{  s :    \mu^s(F)=\infty \}$, and we immediately get 
$$\mathrm{dim}_H F= \sup \ \{  s :   \mathscr{H}^s (F) =\infty \} \leq \sup \ \{s :  \mu^s(F)  =\infty \}=\delta$$ by Lemma \ref{Falconer} and its proof.

We now prove that the reverse inequality also holds. Consider the obvious partition of 
$\mathscr{P}_r=\{ P_{\mathbf{j}} : \  \mathbf{j} \in J_r \}$ in (\ref{basic level-$r$ parallelepiped}), 
which is itself. We write $P^r_{\mathbf{j}}:=P_{\mathbf{j}}$ to make the notation more precise as before. We assume that 
$ \mathcal{T}^{s}(F)=0 $ and show that $\mu^s(F)  =  0$. 
 Then for every $\gamma >0$, there is a finite cover $\mathcal{C}=\{C_{\mathbf{i}}  \}$ of $F$ by n-cubes so that $$\sum_{C_{\mathbf{i}}\in \mathcal{C}} \left( \mathrm{diam}(C_{\mathbf{i}})\right)^{s}<\frac{\gamma}{ 3^{sn}}.$$

For each cube $C_{\mathbf{i}}$ in this cover, consider the basic level-$r$ parallelepipeds $ P^r_{\mathbf{j}}= S_{\mathbf{j}}(\Gamma) $ intersecting $C_{\mathbf{i}}$ and  
$$\mathrm{ diam}  (P^r_{\mathbf{j}})  \leq  \mathrm{ diam}(C_{\mathbf{i}}).$$ 
To be more specific, we pick the smallest $r$  
with the above-mentioned properties.  
Since such an $r$ depends on the multi-index $\mathbf{i}$, denote it by $r_{\mathbf{i}}$. 
Let $Q^{r_{\mathbf{i}}}(\Gamma)$ be the  polytope that is the union of all such parallelepipeds.   Then  $Q^{r_{\mathbf{i}}}(\Gamma)$  covers the part $F\cap C_{\mathbf{i}}$  of $F$ in $C_{\mathbf{i}}$ 
and $$  \left( \mathrm{ diam}  \ Q^{r_{\mathbf{i}}}(\Gamma)\right)^{s} \leq   3^{sn} \left( \mathrm{diam}(C_{\mathbf{i}})\right)^{s}.$$

Due to the properties in 
(\ref{containment}), we may assume that   (i)  $F \subseteq \Gamma,$ \ \ (ii)  $S_j(\Gamma) \subseteq  \Gamma  \ \ \  (1\leq j \leq q)$. This is achieved by Lemma \ref{graph-tile2} and  setting $\mathcal{T}=\mathcal{T}_{r_0}$ and  $A=A_{r_0}$ as explained in the introduction section. 
Then each parallelepiped $ P^{r_{\mathbf{i}}}_{\mathbf{j}}= S_{\mathbf{j}}(\Gamma) $ forming $Q^{r_{\mathbf{i}}}(\Gamma)$ involves higher level parallelepipeds  $P_{\mathbf{j}'}^{r_{\mathbf{i}}'}=S_{\mathbf{j}'}(\Gamma)$ (i.e., $r_{\mathbf{i}}=|\mathbf{j}|<|\mathbf{j}'|=r_{\mathbf{i}}'$) with the same properties as $ P^{r_{\mathbf{i}}}_{\mathbf{j}}$. 
Naturally, each polytope  $Q^{r_{\mathbf{i}}}(\Gamma)$  also contains an arbitrarily higher level polytope $Q^{r'_{\mathbf{i}}}(\Gamma)$ which in turn covers $F\cap C_{\mathbf{i}}$.  Thus 
$ \sum \left( \mathrm{ diam}  \ Q^{r'_{\mathbf{i}}}(\Gamma)\right)^{s} \leq \sum \left( \mathrm{ diam}  \ Q^{r_{\mathbf{i}}}(\Gamma)\right)^{s}$. 
Then we can fix  a large  $r'> \max  r_{\mathbf{i}}$ so that there is a polytope   $Q^{r'}_{\mathbf{i}}(\Gamma)\subseteq Q^{r_{\mathbf{i}}}(\Gamma)$  for each multi-index $\mathbf{i}$ and such polytopes cover $F$.   Here we note that we use each parallelepiped $P_{\mathbf{j}'}^{r'}$ ($|\mathbf{j}'|=r'$) once to form the polytopes $Q^{r'}_{\mathbf{i}}(\Gamma)$. Then 
$$m_{r'}(s,\Gamma) \leq    \sum \left( \mathrm{ diam}  \ Q^{r'}_{\mathbf{i}}(\Gamma)\right)^{s} \leq \sum \left( \mathrm{ diam}  \ Q^{r_{\mathbf{i}}}(\Gamma)\right)^{s}  \leq 3^{sn}\sum_{C_{\mathbf{i}}\in \mathcal{C}} (\mathrm{diam}(C_{\mathbf{i}}))^{s}<\gamma.$$ 
That means for each $\gamma >0$, there exists a natural number $r'$ with $   m_{r'}(s,\Gamma)< \gamma.$ 
Therefore, $ \mathcal{T}^{s}(F)=0$ implies $ \mu^s(F) \leq  m_{r'}(s,\Gamma) < \gamma$; the first inequality follows from the monotonicity of $ m_r'(s,\Gamma)$ in $r'$ and the definition of $\mu^s$.
Then $ \mu^s(F)=0$ because $\gamma >0$ is arbitrary.  That yields $\{s : \mathcal{T}^{s}(F)=0 \} \subseteq \left\{ s :  \mu^s(F) =0 \right\}.$ 
Hence, by Lemma \ref{Falconer}, we reach
$$
\delta=\inf \ \{s :  \mu^s(F) =0 \} \leq \inf \ \{s : \mathcal{T}^{s}(F)=0 \}=\mathrm{dim}_{H}(F)$$
 that concludes the proof.
 \end{pf}

\begin{lemma}\label{limit} \label{limit existence1}   The sequence
  $\{s_r\}$
  given by  Lemma \ref{dimension sequences} is eventually  non-increasing.
\end{lemma} 

\begin{pf}  By Lemma \ref{graph-tile2} and (\ref{non-increasing_m(r)}), 
for each $s$, the  sequence $m_{r}(s,\Gamma)$ is eventually non-increasing in $r$. Then 
$$1=m_{r+1}(s_{r+1},\Gamma) \leq  m_{r}(s_{r+1},\Gamma).$$ Since 
$m_{r}(s,\Gamma)$
is strictly decreasing in $s$ by Lemma \ref{dimension sequences}, we have $s_{r+1}\leq s_{r}$ for each large  $r$.
\end{pf}

\begin{prop}\label{sequence}  
  For the sequence
  $\{s_r\}$
  in  Lemma \ref{dimension sequences} and the unique number $\delta$ in Lemma \ref{dimension sequence_limit},  we have 
    $\mathrm{dim}_H F=\delta=\underset{r \rightarrow \infty}{\lim} \ s_r$.
\end{prop}

\begin{pf} 
By Proposition \ref{dimension}, we already have $\mathrm{dim}_H F=\delta$. 
Let  $f(s)=\underset{r \rightarrow \infty}{\limsup} \left (m_r(s) \right)^{1/r}$ as in Lemma \ref{dimension sequence_limit}.  Then 
$ f(\delta)=1$. 
We give the proof in two steps.

(i) Suppose that there is an accumulation point $u$ of $\{s_r\}$ such that   $\delta < u $. Then there is a subsequence $\{ s_{r_k}\}$ so that  $\delta< \underset{k \rightarrow \infty}{\lim} s_{r_k}=u $. Choose a number $\delta'$ between $\delta $ and $u$. Then, by Lemma \ref{dimension sequences} again, 
$
\left (m_r(\delta') \right)^{1/r} < \left (m_r(\delta) \right)^{1/r}$ for each $r$.
Since  $\{ s_{r_k}\}$   converges to
$u$, we have $\delta'<s_{r_k}$ for large $k$. Then
$$1=\left (m_{r_k}(s_{r_k}) \right)^{1/{r_k}}
<
 \left (m_{r_k}(\delta') \right)^{1/{r_k}}$$ since $m_{r}(s)$ is strictly decreasing in $s$.
 Therefore,
 $1 < \left (m_{r_k}(\delta') \right)^{1/{r_k}}$
 for all large $k.$ This implies that $$1 \leq  \underset{k \rightarrow \infty}{\limsup} \left (m_{r_k}(\delta') \right)^{1/r_k}\leq  \underset{r \rightarrow \infty}{\limsup} \left (m_r(\delta') \right)^{1/r}= f(\delta')< f(\delta)$$ because $f$ is strictly decreasing. This is a contradiction since $ f(\delta)=1$. Thus $u\leq \delta$.


(ii)  By part (i), we have $u\leq \delta $ for each accumulation point $u$ of $\{ s_r\}$.
%
%
%
On the other hand,  there is a subsequence $\{r_k\}$ so that  $f(\delta)=\underset{r \rightarrow \infty}{\limsup}  \left(m_r(\delta) \right)^{1/r}=\underset{{r_k} \rightarrow \infty}{\lim}  \left(m_{r_k}(\delta) \right)^{1/{r_k}}$. 
Note that we may always assume that 
$\mathrm{diam}(\Gamma)<1$ by multiplying   $\Gamma$ and $F$ by a same suitable constant. 
Then using the equality $m_{r}(s_r)=1$ in the definition of $s_r$ and the singular values,  one can see that $\{ s_{r}\}$ is a sequence bounded above by  
\begin{equation}\label{upperbound}
 U:=
 \frac{\log q}{\log \sigma_1^{-1}},
\end{equation}
where $\sigma_1<1$ is the largest singular value of $\mathcal{T}$.
Also, $\{ s_r\}$ is a sequence bounded below by $0$. 
Being a bounded sequence, by the Bolzano-Weierstrass theorem, $\{ s_{r_k}\}$ has in turn a  subsequence $\{s_{r_{k_l}}\}$ converging to an accumulation point $u_\delta$ of $\{ s_r\}$.  
If $u_\delta<\delta $, then there exists an index  $l_0$ so that $s_{r_{k_l}}<\frac{\delta+u_\delta}{2}<\delta$ for $l\geq l_0$. 
By an argument as in  Lemma \ref{dimension sequence_limit} for the first inequality below, we finally reach 
 $$ 1=f(\delta)=\underset{l \rightarrow \infty}{\limsup}  \left(m_{r_{k_l}}(\delta) \right)^{1/{r_{k_l}}} < 
  \underset{l \rightarrow \infty}{\limsup}  \left(m_{r_{k_l}} \left(\frac{\delta+u_\delta}{2} \right) \right)^{1/{r_{k_l}}} \leq\underset{l \rightarrow \infty}{\lim} \left (m_{r_{k_l}}(s_{r_{k_l}}) \right)^{1/{r_{k_l}}}=1,$$ a contradiction again. 
Then we must 
 have $u_\delta=\delta$. 
 
 By the same argument, any subsequence of $\{s_{r_k}\}$ has a subsequence converging to $\delta$. Then  
 $\underset{k \rightarrow \infty}{\lim} s_{r_{k}} =\delta$, i.e. $\delta$ is an accumulation point of $\{ s_{r} \}$. As a result, $\underset{r \rightarrow \infty}{\limsup} \ s_{r} =\delta$ by (i). Finally,  $\underset{r \rightarrow \infty}{\lim} \ s_{r}= \underset{r \rightarrow \infty}{\limsup} \ s_{r} =\delta$ by 
 Lemma  \ref{limit existence1}.
 \end{pf}

\begin{coro} \label{limit existence2} If $s\leq \delta$, then $f(s)=\underset{r \rightarrow \infty}{\lim}  \left(m_r(s,\Gamma) \right)^{1/r}.$
\end{coro}

\begin{pf} By  Lemma \ref{limit existence1}, $\{s_{r}\}$ is eventually non-increasing. Then  by Proposition \ref{sequence},  $$\delta=\underset{r \rightarrow \infty}{\lim} \ s_{r}= \inf s_{r}\leq s_{r}$$ for all sufficiently $r$. 
If $s\leq \delta$, it follows that $s\leq \delta \leq s_{r}$ and $1=m_{r}(s_r,\Gamma)\leq m_{r}(s,\Gamma)$ because $ m_{r}$ is strictly decreasing in $s$.  
%
%
%
%
%
%
Thus the limit $\underset{r \rightarrow \infty}{\lim}  \left(m_r(s,\Gamma) \right)^{1/r}$ exists by Lemma \ref{existence_limit_3}. 
That gives $$f(s)=\underset{r \rightarrow \infty}{\limsup}  \left(m_r(s,\Gamma) \right)^{1/r}=\underset{r \rightarrow \infty}{\lim}  \left(m_r(s,\Gamma) \right)^{1/r}$$ for $s\leq \delta$.
\end{pf}

\section{Lower and Upper Bounds for Dimension: \\ The Proof of Proposition \ref{Main-Result_2}}\label{Reduction}
As we mentioned in  the introduction,  the computation of the dimension sequence $\{ s_r\}$ is highly nontrivial for large $r$. This is because, the number of partitions in (\ref{partition}) gets very large    as $r$ increases. As a result, the solution of $m_r(s)=1$ in 
(\ref{dimension_sequence}) takes longer time.  In this section, we introduce another sequence  to reduce the time complexity for such a calculation. However, that sequence leads to 
upper or lower bounds for the dimension and does not  necessarily lead to the dimension. 

As in the previous sections, let $\Gamma$ be a compact set such that \quad $F, \  S_j(\Gamma)\subseteq \Gamma$. Thus $\mathscr{P}_r$ in (\ref{basic level-$r$ parallelepiped}) depends on $\Gamma$. Our 
reduction of time complexity is concerned with the computation of  $s_r$.    Recall that it is the solution  of  
\begin{equation*}\label{dimension_function}
m_r(s,\Gamma)= \min_{d_{\mathcal{P}}<1}
\sum_{Q_i^r\in \mathscr{Q}_{\mathcal{P}}}  (\mathrm{diam}(Q_i^r))^{s}=1
\end{equation*}
where  $s\geq 0$ and  $\min$  is over all partitions $\mathcal{P}$ of  $\mathscr{P}_r$ with maximum diameter $d_{\mathcal{P}}<1$.  Instead of  this equation, we  will define 
 a simpler equation. For this purpose, let $\Delta_{\mathcal{P}}$ denote the average diameter of a partition 
 $\mathcal{P}$ of $\mathscr{P}_r$ (i.e., the arithmetic mean of the diameters $\mathrm{diam}(Q_i^r)$, where $Q_i^r\in \mathscr{Q}_{\mathcal{P}}$ ). Here we assume that all partitions have at least two elements, i.e., $\#\mathcal{P}\geq 2$. Then define the function 
 
 \begin{equation}\label{dimension_function_3}
\textsf{m}_r(t,\Gamma):=\textsf{m}_r(t):= \min_{d_{\mathcal{P}}<1}  (\#\mathcal{P}) (\Delta_{\mathcal{P}})^{t}
\end{equation}
where  $t\geq 0$ and  $\min$  is over all partitions $\mathcal{P}$ of  $\mathscr{P}_r$  with maximum diameter $d_{\mathcal{P}}<1$. As in the case of the sequence $\{s_r\}$, we have 

\begin{lemma}\label{dimension sequences_2}   Let $\textsf{m}_r(t)$ be the function  defined in (\ref{dimension_function_3}). Then, for every $r \in \mathbb{N}$,

 (i)  $\textsf{m}_r(t)$
 is continuous and strictly decreasing in $t$,

 (ii) there is a
  unique
number     $t_r>0$
such that $\textsf{m}_r(t_r)=1.$
\end{lemma}

\begin{lemma}\label{dimension sequence_limit_2}  Let $\textsf{m}_r(t,\Gamma)$
be the function
 in (\ref{dimension_function_3}).  Then
  $\underset{r \rightarrow \infty}{\limsup} \left (\textsf{m}_r(t,\Gamma) \right)^{1/r}$ exists for each $t\geq 0.$ The function defined by $$g(t):=\underset{r \rightarrow \infty}{\limsup} \left (\textsf{m}_r(t,\Gamma) \right)^{1/r}$$  is continuous and strictly decreasing in $t$. Therefore,  there is a unique number $d>0$ such that $g(d)=1.$
 Further, $d=\underset{r \rightarrow \infty}{\lim} \ t_r.$
\end{lemma}

\underline{In the context of Lemma \ref{existence_limit_3}}, we can clearly replace ``$\limsup$'' 
in Lemma \ref{dimension sequence_limit_2} by ``$\lim$''.This is because, when $ r_1\leq r_2$, for each polytope  $Q_i^{r_1} $ associated with a partition $\mathcal{P}^{r_1}$, there is a  partition $\mathcal{P}^{r_2}$ (with $\#\mathcal{P}^{r_2}=\#\mathcal{P}^{r_1}$) and a polytope 
$Q_i^{r_2}$
associated   with $\mathcal{P}^{r_2}$ so that 
$Q_i^{r_2} \subseteq Q_i^{r_1}$ giving $\left(\Delta_{\mathcal{P}^{r_2}}\right)^t \leq \left(\Delta_{\mathcal{P}^{r_1}}\right)^t$. This again leads to the conclusion that 
$\left(\textsf{m}_r(t) \right)^{1/r}$ is 
non-increasing in $r$ for fixed $t$ so that $\underset{r \rightarrow \infty}{\lim} \left (\textsf{m}_r(t) \right)^{1/r}$ exists,  cf.  Lemma \ref{existence_limit_3}. 

 For the new sequence $\{t_r\}_{r\in \mathbb{N}}$, we have 

\begin{prop}\label{Theorem 1.2} \ 
Let $F =F(\mathcal{T},A)$ be any self-affine set and 
$d=\underset{r \rightarrow \infty}{\lim} \ t_r$ be the unique number in Lemma \ref{dimension sequence_limit_2}. Then  
\begin{description}
  \item[(a)] If   $d>1$ or  $\delta>1$, then   there is an index $r_0$ so that  $t_{r} \leq s_{r}$ for $ r \geq r_0 $. Hence
$\underset{r \rightarrow \infty}{\lim} \ t_{r}=d \leq \delta$.
  \item[(b)] If $d<1$ or  $\delta<1$, then 
 there is an index $r_0$ so that  $s_r\leq t_r$ for $ r \geq r_0 $.
 Thus, 
$\delta \leq  d.$
\end{description}

\end{prop}

\begin{pf} 
\begin{description}
  \item[(a)] It is enough to give the proof for   $d>1$; the other case is similar. Assume that $ d=\underset{r \rightarrow \infty}{\lim} \ t_{r} > 1$.     Then, there is an index $r_0$ such that $t_{r}>1$ for 
  $ r \geq r_0 $.  
To relate the variable $s$ to real analysis, let $p:=s$.  
  
 
(1) Let $p>1$  and $\frac{1}{p}+\frac{1}{q}=1$, that is, $p$ and $q$ are conjugate exponents.   By Hölder's inequality, we have

$$
\sum_{Q_i^r\in \mathscr{Q}_{\mathcal{P}}}  \mathrm{diam}(Q_i^r) \leq  \left(\#\mathcal{P} \right)^{1-1/p} \left(\sum_{Q_i^r\in \mathscr{Q}_{\mathcal{P}}}  \left(\mathrm{diam}(Q_i^r)\right)^{p}\right)^{1/p}   \Longrightarrow  
$$

$$
\left(\#\mathcal{P} \right)(\Delta_{\mathcal{P}})^{s}=\left(\#\mathcal{P} \right)\Delta_{\mathcal{P}}^p \leq \sum_{Q_i^r\in \mathscr{Q}_{\mathcal{P}}}  \left(\mathrm{diam}(Q_i^r)\right)^{p} =  \sum_{Q_i^r\in \mathscr{Q}_{\mathcal{P}}}  \left(\mathrm{diam}(Q_i^r)\right)^{s}\Longrightarrow
$$
$$
 \textsf{m}_r(s)=\min_{d_{\mathcal{P}}<1}\left(\#\mathcal{P} \right)(\Delta_{\mathcal{P}})^{s} \leq \min_{d_{\mathcal{P}}<1} \sum_{Q_i^r\in \mathscr{Q}_{\mathcal{P}}}  \left(\mathrm{diam}(Q_i^r)\right)^{s}=m_r(s). 
 $$
 
(2) If $s=1,$ we clearly have 
$\left(\#\mathcal{P} \right)(\Delta_{\mathcal{P}})^{s}=  \sum_{Q_i^r\in \mathscr{Q}_{\mathcal{P}}}  \left(\mathrm{diam}(Q_i^r)\right)^{s}  \Longrightarrow \textsf{m}_r(s)=m_r(s).$

\medskip
\noindent Then (1) and (2) give  $\textsf{m}_r(s)\leq m_r(s)$. Writing $s=t_{r}$ (for $ r \geq r_0 $) in this inequality, we get $1\leq  m_{r}(t_{r})$ by the definition of $t_{r}$ (i.e., $ \textsf{m}_{r}(t_{r})=1$). It follows that $t_{r} \leq s_{r}$  since 
$ m_{r}(s_{r})=1$ by the definition of $s_{r}$ and $ m_{r}(s)$ is strictly decreasing in $s$ by 
Lemma \ref{dimension sequences}. Hence $d=\underset{r \rightarrow \infty}{\lim}\  t_r \leq \underset{r \rightarrow \infty}{\lim} \ s_r=
\delta$ by Proposition \ref{sequence}. 
\medskip 
 \item[(b)]   
 Let $d=\underset{r \rightarrow \infty}{\lim} \ t_r<1$.  Then, there is an index $r_0$ such that $t_r<1$ for   $ r \geq r_0 $.
      For $p<1$,  Hölder's inequality is reversed in (1), that is, 
$$
  \left(\#\mathcal{P} \right)^{1/q} \left(\sum_{Q^r_i\in \mathscr{Q}_{\mathcal{P}}}  \left(\mathrm{diam}(Q^r_i)\right)^{p}\right)^{1/p}  \leq \sum_{Q^r_i \in \mathscr{Q}_{\mathcal{P}}}  \mathrm{diam}(Q^r_i).$$ As a result, all of the inequalities in case (1) of part (a) are reversed. That gives $m_r(s)\leq \textsf{m}_r(s) $. 
  Writing $s=t_r$, one gets $m_r(t_r)\leq \textsf{m}_r(t_r)=1$   for  $ r \geq r_0 $. 
Then   $ s_r\leq  t_r$  for such $r$ since $ m_r(s)$ is strictly decreasing in $s$. 
Therefore, 
$$\delta=\underset{r \rightarrow \infty}{\lim} \ s_r
 \leq \underset{r \rightarrow \infty}{\lim} \ t_r=d.$$ 
 \end{description}
\end{pf}
%

\begin{remark}  \rm{
 It is not clear  whether  $\mathrm{dim}_H F = \underset{r \rightarrow \infty}{\lim} \ \ t_r=d $ or not. However, $\{t_r\}$ is easier to compute. 
 $\hfill \Box$}
\end{remark}

\section{Remarks on Computational Complexity: The Proof of Proposition \ref{Main-Result_3}}\label{Computational Complexity}

For each partition  $\mathcal{P}$ of $\mathscr{P}_r$ with $d_{\mathcal{P}}<1$, consider the function 
$ f_{\mathcal{P}}(s)=\sum_{Q_i\in \mathscr{Q}_{\mathcal{P}}} (\mathrm{diam}(Q_i))^{s}$ in (\ref{f_P}). Let 
$s_{\mathcal{P}}$ be the solution of $f_{\mathcal{P}}(s)=1$, i.e. $f_{\mathcal{P}}(s_{\mathcal{P}})=1.$

\subsection{On the Solution of Equation (\ref{dimension_sequence})}\label{Solution of Equation }

As $r$ increases, the expression of the function $m_r(s)$ in (\ref{dimension_function_0}) gets more involved. That makes the calculation of $s_r$  (in Theorem \ref{Main-Result})  cumbersome. Therefore, for such computation, we may make use of the following simple results.

\begin{prop}\label{solution_of_s_r}
For every $r\in \mathbb{N}$, we have $s_r= \underset{d_{\mathcal{P}}<1}{\min} \{ s_{\mathcal{P}} \}$.
\end{prop}

\begin{pf}
By the definition of $s_r$, we have $1=m_r(s_r)= \underset{d_{\mathcal{P}}<1}{\min} \ f_{\mathcal{P}}(s_r)\leq f_{\mathcal{P}}(s_r).$ Since $f_{\mathcal{P}}(s)$
is strictly decreasing in $s$, it follows that $s_r\leq s_{\mathcal{P}}$ for each  $\mathcal{P}$ with $d_{\mathcal{P}}<1$. Then $$s_r \leq \underset{d_{\mathcal{P}}<1}{\min} \{ s_{\mathcal{P}} :  f_{\mathcal{P}}(s_{\mathcal{P}})=1 \}.$$

The reverse inequality also holds: Let  $\mathcal{P}_m^r$ denote the partition such that
 $ 1=m_r(s_r)=\underset{d_{\mathcal{P}}<1}{\min} f_{\mathcal{P}}(s_r)=  f_{\mathcal{P}_m^r}(s_r)$, i.e. $s_{\mathcal{P}_m^r}=s_r$. It is then clear that $\underset{d_{\mathcal{P}}<1}{\min} \{ s_{\mathcal{P}} :  f_{\mathcal{P}}(s_{\mathcal{P}})=1 \}\leq s_r$
 and the result follows.
\end{pf}

\medskip 

The situation for the sequence $\{t_r\}$ is the same. So we only state it. 

\begin{prop}
For each partition  $\mathcal{P}$ of $\mathscr{P}_r$ with $d_{\mathcal{P}}<1$, consider the function $ g_{\mathcal{P}}(t):= (\#\mathcal{P}) (\Delta_{\mathcal{P}})^{t}$. Then
for every $r\in \mathbb{N}$, we have $t_r= \underset{d_{\mathcal{P}}<1}{\min} \{ t_{\mathcal{P}} :  g_{\mathcal{P}}(t_{\mathcal{P}})=1 \}.$
\end{prop}

\subsection{Speeding up the Convergence of $s_r$ or $t_r$}\label{Speed}



It turns out that we can replace  the sequences $\{s_r\}$,  $\{t_r\}$ by other sequences with  values closer to the dimension. Additionally, such  variants of $\{s_r\}$,  $\{t_r\}$ may enable us to compute a few more terms. 
Now we present an alternative sequence to   $\{s_r\}$.

\bigskip

 \textbf{Sequences via scaling the diameters of polytopes}\normalfont:    For computation, one may desire to obtain sequences with terms less than or grater than $s_r$ or $t_r$. A faster convergence of dimension sequences may  be obtained if we replace $\mathrm{diam}(Q_{i})$ in (\ref{dimension_function_0}) by $c\ \mathrm{diam}(Q_{i})=\mathrm{diam}(c\ Q_{i})$ 
      for a suitable positive constant $c$. 
When $c=1$, we are in the case of previous sections. That is, we use the polytope tile $\Gamma$ in the proof of Lemma \ref{graph-tile2} and obtain  non-increasing $\{s_r\}$ by (\ref{non-increasing_m(r)}). However, this monotonicity type may change for new sequences corresponding to the other values of $c$ as we shall see below.
 Also small values of the diameters $\mathrm{diam}(Q_{i})$ matter in fractal dimension computation. Therefore, we are usually interested in the other values of $c$. 
In fact, we'd better get 
the maximum diameter $\underset{Q_{i}}{\max} \ \mathrm{diam}(c\ Q_{i})<1$ for all partitions after scaling by $c$, and we can choose such a constant by the inequality  $ \mathrm{diam}(c \ \Gamma)=c\ \mathrm{diam}(\Gamma)<1$. 
      Hence, we will assume that 
      $c$ satisfies 
      $ 
      c\ \mathrm{diam}(\Gamma) <1$.  Of course, this scaling 
      of $\Gamma$ will cause a change 
      in the diameters of the polytopes  $ Q_{i}$ and hence in the functions $m_r(s)$ as follows:  
      
      Let $\mathcal{P}_c=c \ \mathcal{P}$, where  $\mathcal{P}$ is partition of $\mathscr{P}_r$. Then $\mathcal{P}_c$ is a partition of $c\mathscr{P}_r$. In that case,  
      $c \ Q_{i}\subseteq c \ \Gamma$ for all polytopes $Q_{i}$ so that $d_{\mathcal{P}_c}<1$ for all partitions $\mathcal{P}$ by the assumption $ \mathrm{diam}(c \ \Gamma)<1$. Here we may also use the notation $\mathcal{P}^r$ for $\mathcal{P}$ or $\mathcal{P}_c^r$ for $\mathcal{P}_c$  or  $Q_{i}^r$ for $Q_{i}$ to stress the dependence on $r$. 
      The change in $m_r(s)$ in turn  defines a new sequence $\{s'_r\}$ described below. 
   Define 
  \footnotesize \begin{equation}\label{dimension_function_4} F_c:=c \ F, \quad   \quad  \Gamma_c:=c \ \Gamma  \ \quad   \mathrm{and} \quad  \quad 
    m^c_r(s')= m^c_r(s',\Gamma_c):= \min_{\mathcal{P}_c}   \sum_{cQ_{i}\in \mathscr{Q}_{\mathcal{P}_c}} (\mathrm{diam}(c \ Q_{i}))^{s'},
    \end{equation} \normalsize 
 where the minimum is taken over all partitions $\mathcal{P}_c$ of $c\mathscr{P}_r$ this time. Note that we may also write $$m^c_r(s'):= \min_{\mathcal{P}}   \sum_{Q_{i}\in \mathscr{Q}_{\mathcal{P}}} (\mathrm{diam}(c \ Q_{i}))^{s'}.$$ The summation here is different from the one in the definition of $m_r(s)$ in (\ref{dimension_function_0}), where we only take into account of the partitions $\mathcal{P}$ of $\mathscr{P}_r$ with $d_{\mathcal{P}}<1$.
But this is not so bad because through a scaling of $\Gamma$ and $F$ by the same constant, one may always assume that $\mathrm{diam}(\Gamma)<1$ a priori. In that case,  $ Q_{i}\subseteq \Gamma$ for all polytopes $Q_{i}$ so that 
$d_{\mathcal{P}}<1$ for all partitions $\mathcal{P}$ as well as $d_{\mathcal{P}_c}<1$. That assumption will be useful for the following proposition since $m^c_r(s')=c^{s'}\ m_r(s')$ and 
 $$f_c(s'):=\underset{r \rightarrow \infty}{\limsup} \left (m^c_r(s') \right)^{1/r}=\underset{r \rightarrow \infty}{\limsup} \left (c^{s'} m_r(s') \right)^{1/r}=\underset{r \rightarrow \infty}{\limsup} \left (m_r(s') \right)^{1/r}=f(s')$$ under this assumption. It follows that $f_c(\delta)=1$ by Lemma \ref{dimension sequence_limit}. 
Note that  when $c=1$, $s'_r(c)=s_r$ and unlike $s_r$, the solution $s'_r=s'_r(c)$ of the equation $ \left (m^c_r(s') \right)^{1/r}=1$
will depend on $c$ and $r$. 

\begin{prop}\label{scaling_diameter} \rm{(Basic properties)} Let $F$ be a self-affine set with $\delta=\mathrm{dim}_H F$. Assume that $\mathrm{diam}(\Gamma)<1$ and  $\mathrm{diam}(c \ \Gamma)=c\ \mathrm{diam}(\Gamma)<1$.
Given $c>0$, let $s'_r=s'_r(c)$ be the solution of   $\left (m^c_r(s') \right)^{1/r}=1.$
Then

 (i) \ $\underset{r\rightarrow \infty}{\lim} \ s'_r(c)=\delta  \quad   \mathrm{for \ each \ c.}$ 
  
(ii) \
$\ s'_r< s_r 
\ \  \mathrm{if }\ c<1  
\quad  \mathrm{and} \quad 
\ s'_r> s_r 
\  \mathrm{when } \ c>1 
.$ 

(iii) There may be only a finite number of terms  $s'_r(c)$ less than $\delta$. Therefore, $ \{ s'_r \}$ is eventually non-increasing (i.e. for all large $r$). 
\end{prop}

\begin{pf} 

 (i) 
%
Replacing $\mathrm{diam}(Q_{i})$  in (\ref{dimension_function_0}) by $c\ \mathrm{diam}(Q_{i})=\mathrm{diam}(c\ Q_{i})$ is equivalent to the scaling the tile $\Gamma$ and the self-affine set $F$ by $c$ so that dimension does not change and the new sequence $\{s'_r\}$ will still converge to $\mathrm{dim}_H F$: 
 
Apply the proof of Proposition \ref{sequence} to  $F_c, \ \Gamma_c, \ m^c_r(s'), \ s'_r$
to get $\underset{r\rightarrow \infty}{\lim} \ s'_r=\delta=\mathrm{dim}_H F_c$. 



\bigskip 

(ii) 
 Recall  from our observation above that $ m^c_r(s')=c^{s'}\ m_r(s')$ under the assumptions $\mathrm{diam}(\Gamma)<1$ and $\mathrm{diam}(c \ \Gamma)=c\ \mathrm{diam}(\Gamma)<1$. 
Thus $ m^c_r(s_r)=c^{s_r} m_r(s_r)=c^{s_r}$. If $c<1$, then               
$ m^c_r(s_r) < 1$.  Thus, 
$s'_r< s_r$ because $m^c_r(s')$ is strictly decreasing in $s'$. 
%

 In the same manner, if $c>1$,  then $ m^c_r(s_r) > 1 $ so that
$ s_r<s'_r$.

\bigskip


(iii)  
Since $f_c(s')=\underset{r \rightarrow \infty}{\lim} \left (m^c_r(s') \right)^{1/r}=f(s')$ for each $c$, it is strictly decreasing in $s'$ by Lemma \ref{dimension sequence_limit}. Then $s'<\delta$ implies 
$1=f_c(\delta)< f_c(s'):=\underset{r \rightarrow \infty}{\lim} \left (m^c_r(s') \right)^{1/r}$. Therefore, there exists an index $r_0$ such that $1<m^c_r(s')$ for $r\geq r_0$. 
We then get $ (m^c_{r+1}(s'))^{1/(r+1)}< (m^c_{r+1}(s'))^{1/r} $ for  $r\geq r_0$. On the other hand, 
$(m^c_{r+1}(s'))^{1/r}=(c^{s'} m_{r+1}(s'))^{1/r}\leq (c^{s'} m_r(s'))^{1/r}=(m^c_r(s'))^{1/r}$ by (\ref{non-increasing_m(r)}). Eventually, we have 
$(m^c_{r+1}(s'))^{1/(r+1)}<(m^c_r(s'))^{1/r} \quad \quad \mathrm{for} \quad  r\geq r_0.$ This gives 
\begin{equation}\label{decreasing_m^c_r}
(m^c_{{r_{k+1}}}(s'))^{1/(r_{k+1})}<(m^c_{r_k}r(s'))^{1/r_k} \quad \quad \mathrm{for} \quad  r_{k+1} > r_k \geq r_0  \quad \mathrm{and}    \quad  s'<\delta.  
\end{equation}

 Now assume that  $s'_{r_k}<\delta$ for infinitely many indices $r_k\geq r_0 \ (k\in \mathbb{N})$. 
 Writing $s'=s'_{r_k}
 $ in (\ref{decreasing_m^c_r}),
 one obtains  that $\{s'_{r_k}\}_{r_k\geq r_0}$ is  strictly  decreasing.  
 $s'_{r_k}< s'_{r_1}<\delta$ for $r_k>r_1$ since $\{s'_{r_k}\}_{r\geq r_0}$ is decreasing. Finally, taking the limit, we would get the contradiction  
 $\delta=\underset{r \rightarrow \infty}{\lim} \ s'_{r}=\underset{k \rightarrow \infty}{\lim} \ s'_{r_k}\leq s'_{r_1}<\delta$ by part (i). 
 
 For the last assertion, assume the contrary, i.e. if there were a strictly increasing subsequence $\{s'_{r_k}\}$ of $\{s'_r\}$, then we would have  $\delta < s'_{r_{k_0}} $ for some $r_{k_0}>r_0$ by the first assertion. Then $\delta < s'_{r_{k_0}}< s'_{r_k}$ for $k>k_0$ leads to the contradiction $\delta < s'_{r_{k_0}}\leq \underset{k\rightarrow \infty}{\lim} s'_{r_k}=\underset{r \rightarrow \infty}{\lim} \ s'_{r}=\delta$ by part (i) again.
\end{pf}

\bigskip

Likewise,   one can define another sequence $\{t'_r\}$  corresponding to $\{t_r\}$.  Other   variants of the sequences  $\{s_r\}$,  $\{t_r\}$ are possible. 

%
%
%
%
%

\bigskip

%
%
%

We now reduce the number of partitions in (\ref{dimension_function_4}) and consider only one partition to define other sequences. This makes the computation of the terms of dimension sequences easier.  
Let 

$$ f_{\mathcal{P}^r_c}(s):=\left(\sum_{Q_i\in \mathscr{Q}_{\mathcal{P}^r_c}} (\mathrm{diam}(c\ Q_i))^{s}\right)^{1/r}$$ and 
 $s_{_{\mathcal{P}^r_c}}$ be the solution of $f_{\mathcal{P}^r_c}(s)=1$. 
Then
\begin{equation}\label{balanced_sequence}
  f_{\mathcal{P}^r_c}(s_{_{\mathcal{P}^r_c}})=1.
\end{equation}
Here, the solution $s_{_{\mathcal{P}^r_c}}$ depends on the level $r$, the constant $c$ and the partition $\mathcal{P}^r_c$. 
%
 Regarding these sequences,  we have the following.   

\begin{lemma}\label{scaling_diameter_convergence0} Let $F$ be as in Proposition \ref{scaling_diameter}.
  Given $r$,  there exists a positive number 
$c_r$
such that $\underset{r\rightarrow \infty}{\limsup}\ s_{_{\mathcal{P}^r_{c_r}}}\leq \delta$. 
In particular, $c_r$ can be chosen such that $\underset{r\rightarrow \infty}{\lim}\ c_r=0$.
\end{lemma} 
 
\begin{pf} 
  Notice that  $$1=f_{\mathcal{P}^r_c}(s_{_{\mathcal{P}^r_c}})= 
\underset{ Q_{i}\in \mathcal{P}^r_c }{\sum}  (\mathrm{diam}(c \  Q_{i}))^{s_{_{\mathcal{P}^r_c}}} = c^{s_{_{\mathcal{P}^r_c}}} \underset{  Q_{i}\in \mathcal{P}^r_c }{\sum}  (\mathrm{diam}(  Q_{i}))^{s_{_{\mathcal{P}^r_c}}}\Longrightarrow
$$ 
$$
 \left(\frac{1}{c}\right)^{s_{_{\mathcal{P}^r_c}}}= \underset{  Q_{i}\in \mathcal{P}^r }{\sum}  ( \mathrm{diam}( Q_{i}) )^{s_{_{\mathcal{P}^r_c}}} \leq q^r (\mathrm{diam} (\Gamma))^{s_{_{\mathcal{P}^r_c}}} \leq q^r
 $$
 since $ \mathrm{diam} (\Gamma)<1$. 
Fix $r$ arbitrarily. 
Then we have 
\begin{equation}\label{choice of c_r_original}
 0<
 s_{_{\mathcal{P}^r_c}} \leq \frac{\log q^r}{-\log  c  }
\end{equation} 
for all small enough $c$. 
  Recall that $\underset{r\rightarrow \infty}{\lim}\ s_r=\delta$ by Proposition \ref{sequence} or Proposition \ref{scaling_diameter}-(i). Specifically, take $c_r$ to be in the form of $q^{\frac{-r}{s_r}}$ for large $r$. Hence  
$\underset{r\rightarrow \infty}{\lim} \ c_r =0$ and $\frac{\log q^r}{-\log  c_r }=s_r$ so that
$$
 0< s_{_{\mathcal{P}^r_{c_r}}}
 \leq s_r
 $$  by (\ref{choice of c_r_original}). This gives $\underset{r\rightarrow \infty}{\limsup}\ s_{_{\mathcal{P}^r_{c_r}}}\leq \delta$.
\end{pf}

\begin{lemma}\label{scaling_diameter_convergence}  Let $F$ be as in Proposition \ref{scaling_diameter}. For each $c\in (0,1)$, suppose  that  $s_{_{\mathcal{P}^r_c}}$ is eventually non-increasing in $r$. 
Then 
$$\underset{c\rightarrow 0^+}{\lim} \ \left(\underset{r\rightarrow \infty}{\lim}\ s_{_{\mathcal{P}^r_c}} \right)=\delta.$$ 
 \end{lemma}

\begin{pf}
Let 
$h(c):=\underset{r\rightarrow \infty}{\lim}\ s_{_{\mathcal{P}^r_c}}.$ It is enough to show that $\underset{k\rightarrow \infty}{\lim}\ h(c_k)=\delta$ for every sequence $\{c_k>0\}$ converging to $0$.  
Take any such sequence. 

\begin{itemize}
  \item We consider the special sequence $c_r=q^{\frac{-r}{s_{r}}}$ in the proof of Lemma \ref{scaling_diameter_convergence0}. Then for each large $k$, there is an index  $r_k$ with 
$
 c_k \leq c_{r_k}$ and $\underset{k\rightarrow \infty}{\lim} r_k=\infty$. 
Note that for every $r$, \ $s_{_{\mathcal{P}^r_c}}$ is non-decreasing in $c$. This gives 
$
\underset{k\rightarrow \infty}{\limsup} \ s_{_{\mathcal{P}^{r_k}_{c_k}}} \leq 
\underset{k\rightarrow \infty}{\limsup}\ s_{_{\mathcal{P}^{r_k}_{c_{r_k}}}}=\delta$ 
by Lemma \ref{scaling_diameter_convergence0}. 
So 
\begin{equation}\label{lim_with_k}
\underset{k\rightarrow \infty}{\limsup} \ s_{_{\mathcal{P}^{r_k}_{c_k}}}\leq \delta.
\end{equation}\label{limsup}

If $\{s_{_{\mathcal{P}^r_{c_r}}}\}$ is eventually non-increasing in $r$ for each $c\in (0,1)$, then $s_{_{\mathcal{P}^{r}_{c_k}}}\leq s_{_{\mathcal{P}^{r_k}_{c_k}}}
$
 for $r \geq r_{k} \geq r_0$ 
for some $r_0$. 
It follows that $h(c_k)=\underset{r\rightarrow \infty}{\lim} \ s_{_{\mathcal{P}^{r}_{c_k}}}\leq s_{_{\mathcal{P}^{r_k}_{c_k}}}
$. Then 
\begin{equation}\label{limsup}
 \underset{k\rightarrow \infty}{\limsup} \ h(c_k)\leq \underset{k\rightarrow \infty}{\limsup} \  s_{_{\mathcal{P}^{r_k}_{c_k}}} 
\leq \delta
\end{equation}
by (\ref{lim_with_k}). 

  \item Recall that $m^c_r(s') =\underset{\mathcal{P}^r_c}{\min} \ f_{\mathcal{P}^r_c}(s') \leq f_{\mathcal{P}^r_c}(s')$, which gives 
$s'_r(c)\leq s_{_{\mathcal{P}^r_c}}$.  Then, by Proposition \ref{scaling_diameter}-(iii)  and the last inequality, we get  $\delta\leq s'_{r}(c_k) \leq s_{_{\mathcal{P}^{r}_{c_k}}}$  for $r\geq r_0$ 
for some $r_0$.  That gives $\delta\leq \underset{r\rightarrow \infty}{\lim} \ s_{_{\mathcal{P}^{r}_{c_k}}}=h(c_k)$ for every $k$.  
Therefore 
\begin{equation}\label{liminf}
\delta\leq \underset{k\rightarrow \infty}{\liminf} \ h(c_k).
\end{equation}
\end{itemize}

Combining the two inequalities in (\ref{limsup}) and (\ref{liminf}), we get 
$$\delta\leq  \underset{k\rightarrow \infty}{\liminf} \ h(c_k) \leq  \underset{k\rightarrow \infty}{\limsup} \ h(c_k)\leq \delta$$ leading to 
\begin{equation*}
\underset{k\rightarrow \infty}{\lim} \ h(c_k) = \delta. 
\end{equation*}
 \end{pf}

\bigskip

\begin{remark}
\rm{
  In the computation, we may not be able to  use all partitions because of time complexity and insufficient memory of computers. On the other hand, if we use certain partitions,  the computed values of $s_r$ may be far from the dimension. But even in such a case, we obtain approximate values of $s'_r$ closer to the dimension than approximate values of $s_r$ if $\delta \neq s_r$. The reason is that 
 $\ s'_r(c)< s_r \ \  \mathrm{when}\ c<1  $ by Proposition \ref{scaling_diameter}-(ii) and both sequences $s'_{r_k}$ and $s_r$ are eventually non-increasing by Proposition \ref{scaling_diameter}-(iii).  
In this way, a balance between the two above-mentioned  undesired cases  may be found. 
\hfill  $\Box$ 
}
\end{remark} 
\bigskip

We  consider a special case of (\ref{balanced_sequence}). 
 Let $\mathcal{P}_{o_{_r}}$ be the \textit{obvious partition} of $\mathscr{P}_r$ of level $r$, that is,  
$$
\mathcal{P}_{o_{_r}}:=\{ \{P^r_{\mathbf{j}} \} :  |\mathbf{j}|=r \},
$$
where $P^r_{\mathbf{j}}=P_{\mathbf{j}}=S_{\mathbf{j}}(\Gamma)$ are the basic parallelepipeds as in the introduction.

We now consider another special case of (\ref{balanced_sequence}). 
It is a   partition of level $r$ and denote it by $\mathcal{P}_{d_{_r}}$ to mean the dimension partition of $\mathscr{P}_r$. Define the \textit{dimension partition} of $\mathscr{P}_r$ of level $r$ by
\begin{equation}\label{dimension_p} 
\mathcal{P}_{d_{_1}}:=\mathcal{P}_{o_{_1}} \quad  \quad \mathrm{and} \quad \quad 
\mathcal{P}_{d_{_r}}:=\left\{ \left\{ Q^r_{j}:=\underset{|\mathbf{j}|=r-1 }{\bigcup} P_{j\mathbf{j}} \right\} :  j\in \{1,2,...,q\} \   \right\} \quad \mathrm{for} \quad r\geq 2.
\end{equation} \normalsize 
Let 
$$ f_r(s):=f_r(c,s):=\left(\underset{ Q^r_{j}\in \mathcal{P}_{d_{_r}} }{\sum}  (\mathrm{diam}(c \ Q^r_{j}))^{s}\right)^{1/r}.
$$
We denote the solution of $f_r(s)=1$ by $d_r(c)$.

\begin{prop}\label{scaling_diameter_convergence2}  Let $F$ be as in Proposition \ref{scaling_diameter}. Then 

 $$\underset{c\rightarrow 0^+}{\lim} \ \left(\underset{r\rightarrow \infty}{\lim}\ d_{r}(c) \right)=\delta,$$ where 
  $ f_r(d_{r}(c))=1$. 

 \end{prop}

\begin{pf}  The proof  follows from Lemma \ref{scaling_diameter_convergence} upon observing  the sequence $\{d_r(c)\}$ is eventually non-increasing for each $c\in (0,1)$. In (\ref{non-increasing_diameter}), replace 
$Q_i^{r_1+1}$ and $Q_i^{r_1}$ by $Q^{r+1}_{j}$ and $Q^{r}_{j}$ respectively. That gives 

$$\underset{ Q^{r+1}_{j}\in \mathcal{P}_{d_{_{r+1}}} }{\sum}  (\mathrm{diam}(c \ Q^{r+1}_{j}))^{s}=f_{r+1}(s)\leq f_r(s)=\underset{ Q^r_{j}\in \mathcal{P}_{d_{_r}} }{\sum}  (\mathrm{diam}(c \ Q^r_{j}))^{s}.$$
Then $ f_{r+1}(d_{r}(c))\leq f_r(d_{r}(c))=1$ and this
results in $d_{r+1}(c)\leq d_r(c)$ because $f_r(s)$ is non-increasing  in 
$s$. This means that $\{d_r(c)\}$ is eventually non-increasing in $r$.  
By Lemma \ref{scaling_diameter_convergence}, we have $\underset{c\rightarrow 0^+}{\lim} \ \left(\underset{r\rightarrow \infty}{\lim}\ d_r(c) \right)=\delta$. 
%
\end{pf} 

\bigskip

We note that  a similar approach applies in the case of box dimensions.

\end{document}